\documentclass[a4paper,12pt]{article}
\usepackage[english]{babel}
\usepackage{cmap}
\usepackage[T2A]{fontenc}
\usepackage[cp1251]{inputenc}
\usepackage{amsthm}
\usepackage[tbtags]{amsmath}
\usepackage{amsfonts,amssymb}
\usepackage[usenames]{color}
\usepackage[normalem]{ulem}
\usepackage{booktabs}

\begin{document}

\newtheorem{remark}{Remark}
\newtheorem{example}{Example}
\newtheorem{definition}{Definition}
\newtheorem{theorem}{Theorem}
\newtheorem{lemma}{Lemma}
\newtheorem{proposition}{Proposition}
\newtheorem{corollary}{Corollary}

\begin{center}
\textbf{Finite-dimensional Non-commutative Centrally Essential Algebras of Small dimensions over Fields: Structure and Complete Classification}
\end{center}

\begin{center}
A.N. Abyzov\footnote{Kazan (Volga Region) Federal University; email: adel.abyzov@kpfu.ru},
O.V. Lyubimtsev\footnote{Nizhny Novgorod State University named after N.I. Lobachevsky; email: oleg\_lyubimcev@mail.ru},
A.A. Tuganbaev\footnote{National Research University MPEI, Lomonosov Moscow State University; email: tuganbaev@gmail.com}
\end{center}

\textbf{Abstract.} An associative algebra $R$ with unity over a field $F$ is called centrally essential if for every nonzero element $a \in R$ there exist nonzero central elements $x, y \in Z(R)$ such that $ax = y$. In this paper we develop a general structure theory of finite-dimensional non-commutative centrally essential algebras of small dimensions over an arbitrary field $F$ (without restrictions on the cardinality, characteristic, or perfection of the field $F$). It is shown that, unlike finite rings, over imperfect fields of characteristic $p > 0$ in dimension $8$ there exist local non-commutative centrally essential algebras in which the Jacobson radical is entirely contained in the center ($J(R) \subseteq Z(R)$), which disproves a direct generalization of Herstein's theorem on central nilpotent elements. Nevertheless, it is proved that over any field $F$ the minimal dimension of a non-commutative centrally essential $F$-algebra is $6$, and every $6$-dimensional algebra of this class is local, has trivial residue field $R/J(R) \cong F$, center of dimension $4$, intersection $Z_0 = Z(R) \cap J(R)$ of dimension $3$ with zero multiplication ($Z_0^2 = 0$), and annihilator $W_0 = \operatorname{Ann}_R(J(R)) \cap Z_0$ of dimension $1$ or $2$. A complete classification of $6$-dimensional non-commutative centrally essential algebras up to isomorphism is obtained over arbitrary fields of characteristic $\operatorname{char}(F) \neq 2, 3$, over perfect (and in particular finite) fields of characteristic $2$, and over finite and algebraically closed fields of characteristic $3$, and exact lists and numbers of isomorphism classes are computed over algebraically closed fields of all characteristics, the field of real numbers $\mathbb{R}$, and all finite fields $\mathbb{F}_q$.


The work of A. N. Abyzov was carried out within the framework of the development program of the Scientific and Educational Mathematical Center of the Volga Federal District (agreement No. 075-02-2026-1328/1). The work of O.~V.~Lyubimtsev was carried out with financial support from the Ministry of Education and Science of the Russian Federation, project H-044-0\_2026-2028, and the Scientific and Educational Mathematical Center ``Mathematics of Future Technologies''. The research of A.~A.~Tuganbaev was carried out with the support of the Russian Science Foundation, project No. 26-11-00001.

\textbf{MSC2020 database 16D25, 16R99}

\section{Introduction and constructions of algebras of small dimensions}

Let $F$ be an arbitrary field. All $F$-algebras considered in this paper are assumed to be associative and to contain a nonzero unity $1 \neq 0$. By $Z(R)$ we denote the center of the algebra $R$, by $J(R)$ its Jacobson radical, and by $R^*$ the group of invertible elements. For a subset $S \subseteq R$, by $\operatorname{Ann}_R(S) = \{r \in R \mid rS = 0\}$ we denote the left annihilator of $S$ in $R$.

An algebra $R$ over a field $F$ with center $Z = Z(R)$ is called \textbf{centrally essential} if for every nonzero element $a \in R$ there exist nonzero central elements $x, y \in Z$ such that $ax = y$. In other words, for every $a \in R \setminus \{0\}$ we have
$aZ \cap Z \neq \{0\}$, i.e., the module $R_Z$ is an essential extension of the module $Z_Z$. The study of centrally essential rings and algebras has been actively developed in recent years in the works of V.~T.~Markov, A.~A.~Tuganbaev, O.~V.~Lyubimtsev, and A.~N.~Abyzov \cite{MT18, MT19, LT25IJ, ALT26}. In \cite[Proposition 3.3]{MT18} it was established that every semiprime centrally essential algebra is commutative. Consequently, every finite-dimensional non-commutative centrally essential $F$-algebra $R$ necessarily has a nonzero nilpotent Jacobson radical $J(R)$. Moreover, in a centrally essential algebra all idempotents are central \cite[Lemma 2.3]{MT18}, so by the theorem on lifting of idempotents every finite-dimensional centrally essential $F$-algebra decomposes uniquely into a direct product $R \cong R_1 \times R_2 \times \dots \times R_m$ of local centrally essential $F$-algebras.

Finite non-commutative centrally essential rings of minimal order were previously studied in~\cite{ALT26}, where it was shown that for every prime number $p$ the minimal order of a finite non-commutative centrally essential ring whose additive group is a $p$-group equals $p^6$, while the smallest order among all finite non-commutative centrally essential rings is $2^6 = 64$, and the corresponding structural and classification results were obtained. The present paper develops a parallel theory for finite-dimensional algebras of small dimensions over an arbitrary field $F$, establishing a natural analogue of this result in the form of the minimal dimension~$6$. However, the transition from finite rings to algebras over an arbitrary field requires substantially different methods of proof. In the finite case, a key role is played by the finiteness of the residue field, counting the orders of additive groups, and Herstein's theorem on periodic rings with central nilpotent elements~\cite{H54}, which guarantees that the Jacobson radical is not central. Over an arbitrary field $F$, these tools are no longer available, and a direct generalization of Herstein's theorem fails. Therefore, the proofs of the structural theorems in this work rely on a linear-algebraic analysis of multiplication operators and properties of finite field extensions, while the classification is reduced to describing the orbits of the affine group $\operatorname{Aff}_1(F)$ on the space of polynomials of degree at most~$3$ and the orbits of the group $\operatorname{GL}_2(F)$ on the space of symmetric trilinear forms. Moreover, the resulting list of isomorphism classes depends essentially on arithmetic invariants of the base field $F$, namely its characteristic, perfectness, the group of square classes $F^*/(F^*)^2$, the Artin--Schreier quotient group $F/\wp(F)$, and the projective equivalence classes of binary cubic forms over $F$.

We begin by presenting examples of classical constructions of finite-dimensional non-commutative centrally essential algebras and show why they either give dimension at least $8$ or do not lead to centrally essential algebras at all.

\textbf{Example 1.1.} (Grassmann algebras {\cite{MT19}})
Let $V$ be a finite-dimensional vector space over a field $F$ of characteristic
$\operatorname{char}(F) \neq 2$ with basis $e_1, e_2, \dots, e_n$, and let $\Lambda(V)$ be its Grassmann algebra of dimension $\dim_F \Lambda(V) = 2^n$. The center $Z(\Lambda(V))$ is generated by all monomials of even degree, and for odd $n$ also by the element of highest degree
$e_1 \wedge e_2 \wedge \dots \wedge e_n$. For even $n \ge 2$, for any odd element
$e_1$ its product with any element of $Z(\Lambda(V)) = \Lambda^{\operatorname{even}}(V)$ remains in $\Lambda^{\operatorname{odd}}(V)$, whence $e_1 Z(\Lambda(V)) \cap Z(\Lambda(V)) = \{0\}$, so the algebra $\Lambda(V)$ is not centrally essential.

For odd $n \ge 3$ we have $Z(\Lambda(V)) = \Lambda^{\operatorname{even}}(V) \oplus F(e_1 \wedge \dots \wedge e_n)$. Take an arbitrary element $a \in \Lambda(V) \setminus \{0\}$. If
$a \in Z(\Lambda(V))$, then $a \cdot 1 = a \in Z(\Lambda(V)) \setminus \{0\}$. If
$a \notin Z(\Lambda(V))$, decompose $a = a_{\operatorname{even}} + a_{\operatorname{odd}}$, where $a_{\operatorname{odd}} \in \Lambda^{\operatorname{odd}}(V) \setminus F(e_1 \wedge \dots \wedge e_n)$, and denote by $r \le n - 2$ the minimal (odd) degree of a nonzero homogeneous component $a_r$ of $a_{\operatorname{odd}}$. Choosing an additional basis monomial $m \in \Lambda^{n-r}(V)$ of even degree $n - r \ge 2$ complementary to some monomial occurring in $a_r$ with nonzero coefficient, we obtain
$m \in \Lambda^{\operatorname{even}}(V) \subseteq Z(\Lambda(V))$,
$a_{\operatorname{even}} m \in \Lambda^{\operatorname{even}}(V) \subseteq Z(\Lambda(V))$ and
$a_{\operatorname{odd}} m = a_r m = \lambda (e_1 \wedge \dots \wedge e_n) \in Z(\Lambda(V)) \setminus \{0\}$ (all components of degree $> r$ are annihilated upon multiplication by $m$). Since $a_{\operatorname{even}} m$ and $a_r m$ lie in direct summands of different parity,
$am \in Z(\Lambda(V)) \setminus \{0\}$. The smallest non-commutative centrally essential Grassmann algebra arises for $n = 3$ and has dimension $\dim_F \Lambda(F^3) = 2^3 = 8$, while
$\dim_F Z(\Lambda(F^3)) = 5$.

\textbf{Example 1.2.} (Modular group algebras {\cite{MT18}})
Let $F$ be a field of characteristic $p > 0$ and $G$ a finite non-abelian group. By Maschke's theorem, if $p \nmid |G|$, the group algebra $FG$ is semisimple and therefore cannot be a non-commutative centrally essential algebra. According to \cite[Theorem 1.1]{MT18}, the algebra $FG$ is centrally essential if and only if $G = P \times A$, where $A$ is an abelian group and $P$ is a Sylow $p$-subgroup whose group algebra $FP$ is centrally essential (in particular, this holds for every finite $p$-group of nilpotency class $2$). Since groups of orders $p$ and $p^2$ are abelian, the minimal dimension of a non-commutative centrally essential group algebra is $\dim_F FP = p^3 \ge 8$ (for $p = 2$ these are the algebras $F[D_8]$ and $F[Q_8]$ of dimension $8$).

\textbf{Example 1.3.} (Truncated skew polynomial algebras)
Let $K/F$ be a quadratic extension of fields ($[K : F] = 2$) with nontrivial $F$-automorphism
$\sigma \in \operatorname{Gal}(K/F)$, $\sigma \neq \operatorname{id}_K$, and let $R_n = K[x; \sigma]/(x^n)$
($n \ge 2$) be the truncated skew polynomial algebra with commutation rule
$x \alpha = \sigma(\alpha) x$ ($\alpha \in K$). Then for no $n \ge 2$ is the algebra $R_n$ centrally essential. Indeed, an element
$f = c_0 + c_1 x + \dots + c_{n-1} x^{n-1} \in R_n$ ($c_i \in K$) lies in the center $Z(R_n)$ if and only if $f \alpha = \alpha f$ for all $\alpha \in K$ and $fx = xf$. The condition
$f \alpha = \alpha f$ means that $c_i (\sigma^i(\alpha) - \alpha) = 0$ for all
$0 \le i \le n - 1$. Since $\sigma^2 = \operatorname{id}_K$ and $\sigma \neq \operatorname{id}_K$, for every odd $i$ there exists $\alpha \in K$ with $\sigma^i(\alpha) = \sigma(\alpha) \neq \alpha$. Hence $c_i = 0$ for all odd $i$. The condition $fx = xf$ gives $\sigma(c_i) = c_i$ for all
$0 \le i \le n - 2$, i.e., $c_i \in F$ for all even $i \le n - 2$ (for odd $n$ the leading coefficient $c_{n-1} \in K$ is arbitrary). Thus
$$
Z(R_n) = \bigoplus_{\substack{0 \le 2k < n - 1}} F x^{2k} \;\oplus\; \begin{cases} K x^{n-1}, & \text{if } n \text{ is odd}, \\ 0, & \text{if } n \text{ is even}, \end{cases}
$$
consists exclusively of polynomials with even powers of $x$. Therefore, for the nonzero element
$x \in R_n$, the product $xz$ for any $z \in Z(R_n)$ contains only odd powers of $x$, whence $x Z(R_n) \cap Z(R_n) = \{0\}$. Consequently, $R_n$ is not centrally essential.

In passing from finite rings (see \cite{ALT26}) to finite-dimensional algebras over an arbitrary field $F$, a fundamental obstruction also arises connected with Herstein's theorem \cite{H54}: in a finite ring, the non-centrality of the Jacobson radical follows from Herstein's theorem on periodic rings with central nilpotents. The following example shows that this property fails already in algebras of dimension $8$.

\textbf{Example 1.4.}
Let $F = \mathbb{F}_2(s, t)$ be the field of rational functions in two variables over $\mathbb{F}_2$. Define an $F$-algebra $R$ by generators $a, b, w$ and defining relations:
$$a^2 = s \cdot 1, \quad b^2 = t \cdot 1, \quad w^2 = 0, \quad aw = wa, \quad bw = wb, \quad ab + ba = w.$$
Then:
\begin{enumerate}
    \item The algebra $R$ has dimension $\dim_F R = 8$ with basis $\{1, a, b, ab, w, aw, bw, abw\}$.
    \item The algebra $R$ is local, its Jacobson radical equals
    $J(R) = Rw = \langle w, aw, bw, abw \rangle_F$, with $J(R)^2 = 0$, and the residue field $R/J(R) \cong F(\sqrt{s}, \sqrt{t})$ is a purely inseparable extension of the field $F$ of degree $4$.
    \item All nilpotent elements of the algebra $R$ are central, and
    $Z(R) = F \cdot 1 \oplus J(R)$.
    \item The algebra $R$ is a non-commutative centrally essential $F$-algebra.
\end{enumerate}

\textbf{Proof.} 1--2. From the defining relations it follows that every monomial in $a, b, w$ reduces to an $F$-linear combination of the eight elements $\{1, a, b, ab, w, aw, bw, abw\}$, whence
$\dim_F R \le 8$.

To establish the exact equality $\dim_F R = 8$, set $K = F(\sqrt{s}, \sqrt{t})$ ($[K : F] = 4$) and consider the $8$-dimensional $F$-vector space $M = K \oplus K\varepsilon$ ($\varepsilon^2 = 0$). Let $D : K \to K$ be the unique $F(\sqrt{t})$-linear derivation of the field $K$ defined by the condition $D(\sqrt{s}) = 1$, i.e., in the $F$-basis $\{1, \sqrt{s}, \sqrt{t}, \sqrt{st}\}$ of the field $K$ the map $D$ sends $c_0 + c_1\sqrt{s} + c_2\sqrt{t} + c_3\sqrt{st}$ to $c_1 + c_3\sqrt{t}$ (the Leibniz rule is verified directly taking into account $\operatorname{char}(F) = 2$). Define $F$-linear operators $L_a, L_b, L_w \in \operatorname{End}_F(M)$ by the formulas:
$$
L_a(x + y\varepsilon) = \sqrt{s}\, x + \sqrt{s}\, y\varepsilon, \,\, L_b(x + y\varepsilon) = \sqrt{t}\, x + (\sqrt{t}\, y + D(x))\varepsilon, \,\, L_w(x + y\varepsilon) = x\varepsilon.
$$
By direct substitution, taking into account $\operatorname{char}(F) = 2$ and $D(\sqrt{t}\, x) = \sqrt{t}\, D(x)$, we obtain:
$$
L_a^2(x + y\varepsilon) = s(x + y\varepsilon), \,\, L_w^2 = 0, \,\, L_a L_w = L_w L_a, \,\, L_b L_w = L_w L_b,
$$
$$
L_b^2(x + y\varepsilon) = tx + \bigl(\sqrt{t}(\sqrt{t}\, y + D(x)) + D(\sqrt{t}\, x)\bigr)\varepsilon =
$$
$$
tx + \bigl(ty + 2\sqrt{t}\, D(x)\bigr)\varepsilon = t(x + y\varepsilon),
$$
$$
(L_a L_b + L_b L_a)(x + y\varepsilon) = \bigl(\sqrt{s}\, D(x) + D(\sqrt{s}\, x)\bigr)\varepsilon = D(\sqrt{s})\, x\varepsilon = x\varepsilon = L_w(x + y\varepsilon).
$$
Consequently, the correspondence $a \mapsto L_a$, $b \mapsto L_b$, $w \mapsto L_w$ defines an algebra homomorphism $\rho : R \to \operatorname{End}_F(M)$. Applying the images of the eight elements $\{1, a, b, ab, w, aw, bw, abw\}$ to the vector $1 \in M$ (taking into account $D(1) = 0$), we obtain eight vectors $\{1, \sqrt{s}, \sqrt{t}, \sqrt{st}, \varepsilon, \sqrt{s}\varepsilon, \sqrt{t}\varepsilon, \sqrt{st}\varepsilon\}$ forming an $F$-basis of the space $M$. Hence these eight elements are linearly independent in $R$, $\dim_F R = 8$, and $\rho$ is injective.

The two-sided ideal $Rw = \langle w, aw, bw, abw \rangle_F$ has dimension $4$ and satisfies $(Rw)^2 = 0$. In the quotient algebra $R/Rw$ the relations $\bar{a}^2 = s$, $\bar{b}^2 = t$, $\bar{a}\bar{b} = \bar{b}\bar{a}$ hold, so $R/Rw \cong K$ is a field. Consequently, $J(R) = Rw$ and the algebra $R$ is local.

3. Since the algebra $R/Rw \cong K$ is commutative, we have $[R, R] \subseteq Rw$. Since $w \in Z(R)$ and $w^2 = 0$, for any $x, y \in R$ we have $[xw, y] = [x, y]w \in Rw^2 = \{0\}$, whence
$J(R) = Rw \subseteq Z(R)$. Conversely, let $r = c_0 \cdot 1 + c_1 a + c_2 b + c_3 ab + j \in Z(R)$ ($c_i \in F$, $j \in J(R)$). Since $j \in Z(R)$, we have:
$$
0 = [r, a] = c_2 [b, a] + c_3 a[b, a] = c_2 w + c_3 aw,
$$
$$
0 = [r, b] = c_1 [a, b] + c_3 [a, b]b = c_1 w + c_3 bw.
$$
By linear independence of $w, aw, bw$ we obtain $c_1 = c_2 = c_3 = 0$, i.e., $Z(R) = F \cdot 1 \oplus J(R)$. Since $R/J(R)$ is a field, every nilpotent element of the algebra $R$ lies in $J(R) \subseteq Z(R)$.

4. The algebra $R$ is non-commutative, since $[a, b] = w \neq 0$. For any $r \in R \setminus J(R)$, the element $r$ is invertible in the local ring $R$, so $0 \neq rw \in J(R) \subseteq Z(R)$. For
$r \in J(R) \setminus \{0\}$ we have $r \cdot 1 = r \in Z(R) \setminus \{0\}$. Hence the algebra $R$ is centrally essential.$\square$

The main results of the paper are Theorems 1.1, 1.2, and 1.3.

\textbf{1.1. Theorem.} Over an arbitrary field $F$ there exist no non-commutative centrally essential $F$-algebras $R$ of dimension $\dim_F R \le 5$. The minimal possible dimension of a non-commutative centrally essential $F$-algebra is $6$.

\textbf{1.2. Theorem.} Let $F$ be an arbitrary field and $R$ a non-commutative centrally essential $F$-algebra of minimal dimension $\dim_F R = 6$. Then:
\begin{enumerate}
    \item The algebra $R$ is local.
    \item The residue field $R/J(R)$ is isomorphic to the base field $F$, and the Jacobson radical $J(R)$ has dimension $\dim_F J(R) = 5$.
    \item The center $Z(R)$ has dimension $\dim_F Z(R) = 4$, the intersection $Z_0 = Z(R) \cap J(R)$ has dimension $\dim_F Z_0 = 3$, and the annihilator $W_0 = \operatorname{Ann}_R(J(R)) \cap Z_0$ has dimension $\dim_F W_0 \in \{1, 2\}$.
\end{enumerate}

\textbf{1.3. Theorem.} Let $R$ be a non-commutative centrally essential algebra of dimension $6$ over an arbitrary field $F$, $J = J(R)$, $Z_0 = Z(R) \cap J$, and $W_0 = \operatorname{Ann}_R(J) \cap Z_0$. Then:
\begin{enumerate}
    \item The inclusions $J^2 \subseteq Z_0$, $[J, J] \subseteq W_0$, $J Z_0 \subseteq W_0$, $Z_0^2 = 0$, $J^3 \subseteq W_0$, and $J^4 = 0$ hold.
    \item A finite-dimensional local $F$-algebra $R$ with $R/J \cong F$, $W_0 \neq \{0\}$, and $J Z_0 \subseteq Z_0$ is centrally essential if and only if $\operatorname{Ann}_J(Z_0) \subseteq Z_0$ (and if $Z_0^2 = 0$, if and only if $\operatorname{Ann}_J(Z_0) = Z_0$).
    \item If $\dim_F W_0 = 2$, then $J^2 \subseteq W_0$ and $J^3 = 0$.
\end{enumerate}

From Theorem 1.3 it follows that over any field $F$ the class of $6$-dimensional non-commutative centrally essential algebras splits into three disjoint families distinguished by the invariants
$\dim_F W_0$ and $\dim_F J^3$:
\begin{itemize}
    \item \textbf{Family 1:} $\dim_F W_0 = 2, \, J^2 \subseteq W_0, \, J^3 = 0$;
    \item \textbf{Family 2:} $\dim_F W_0 = 1, \, J^2 \subseteq W_0, \, J^3 = 0$;
    \item \textbf{Family 3:}
    $\dim_F W_0 = 1, \, J^2 \not\subseteq W_0, \, J^3 = W_0 \neq 0, \, J^4 = 0$.
\end{itemize}

The classification of Family 1 is obtained in Propositions 5.2--5.5, and the classification of Families 2 and 3 in Propositions 6.3--6.6.

\section{Proof of Theorem 1.1}

Throughout, for a local ring $R$ we set $Z = Z(R)$, $J = J(R)$, $Z_0 = Z \cap J$, and $W_0 = \operatorname{Ann}_R(J) \cap Z_0$.

\textbf{2.1. Lemma.}
Let $R$ be a local Artinian centrally essential ring. Then:
\begin{enumerate}
    \item The annihilator $\operatorname{Ann}_R(Z_0) = \{r \in R \mid r Z_0 = 0\}$ is contained in the center $Z(R)$.
    \item If $J \neq 0$, then the subgroup $W_0 = \operatorname{Ann}_R(J) \cap Z_0$ is nonzero and is a two-sided ideal in $R$.
    \item The residue division ring $K = R/J$ is a field, i.e., $[R, R] \subseteq J$, and $W_0$ is a vector space over the field $K = R/J$.
\end{enumerate}

\textbf{Proof.}
1. Let $0 \neq r \in \operatorname{Ann}_R(Z_0)$. By central essentiality there exists
$z \in Z \setminus \{0\}$ such that $0 \neq rz \in Z$. From $r Z_0 = 0$ it follows that
$z \notin Z_0 = Z \cap J$. Since $R$ is local, $z \in R^*$ and $z^{-1} \in Z$, whence
$r = (rz)z^{-1} \in Z$.

2. If $J \neq 0$, the radical $J$ is nilpotent of some index
$k \ge 2$ ($J^{k-1} \neq 0, J^k = 0$). For any $0 \neq a \in J^{k-1}$ we have
$a \in \operatorname{Ann}_R(J) \subseteq \operatorname{Ann}_R(Z_0) \subseteq Z$, so
$0 \neq J^{k-1} \subseteq W_0$. For any $w \in W_0$ and $r \in R$ we have $(rw)J = r(wJ) = 0$, whence $rw \in \operatorname{Ann}_R(J) \cap J \subseteq Z \cap J$, i.e., $rw = wr \in W_0$, and $W_0$ is a two-sided ideal in $R$.

3. If $J = 0$, then the ring $R$ is semiprime and commutative by \cite[Proposition 3.3]{MT18}. If
$J \neq 0$, then by \cite[Proposition 2.4]{MT19} the quotient ring $K = R/J$ is a field. Hence $[R, R] \subseteq J$, $K = R/J$ is a field, and the ideal $W_0$ with $JW_0 = W_0 J = 0$ is naturally endowed with the structure of a vector space over $K = R/J$.~$\square$

\textbf{2.2. Lemma.}
Let $R$ be a local non-commutative centrally essential algebra over a field $F$ of dimension
$\dim_F R \le 7$. Then the Jacobson radical $J = J(R)$ is not contained in the center $Z(R)$, i.e., $Z_0 \subsetneq J$. In particular, $\{0\} \subsetneq W_0 \subsetneq Z_0$ and $\dim_F Z_0 \ge 2$.

\textbf{Proof.}
Suppose that $J \subseteq Z(R)$. By Lemma 2.1 the quotient algebra $K = R/J$ is a field of finite degree $f = [K : F]$. Since the factors $J^i / J^{i+1}$ ($i \ge 0$) are vector spaces over $K$, the number $f$ divides $\dim_F R = \sum_{i \ge 0} \dim_F(J^i / J^{i+1})$. If
$f = \dim_F R$, then $J = 0$ and the algebra $R \cong K$ is commutative. Contradiction. Hence $f$ is a proper divisor of the number $\dim_F R \le 7$, i.e., $f \in \{1, 2, 3\}$. A field extension $K/F$ of degree $f \in \{1, 2, 3\}$ has no intermediate subfields, so $K = F(\bar{a})$ for some $\bar{a} = a + J \in K$. Then $R = F[a] + J$, and since $J \subseteq Z(R)$, the algebra $R$ is commutative. Again a contradiction.

Therefore there exists $r \in J \setminus Z_0$. By central essentiality there is
$x \in Z \setminus \{0\}$ such that $0 \neq rx \in Z$. If $x \notin J$, then $x \in R^*$ and
$x^{-1} \in Z$, whence $r = (rx)x^{-1} \in Z \cap J = Z_0$. Contradiction. Hence $x \in Z_0$. Since $rx \neq 0$ and $r W_0 = 0$, we have $x \notin W_0$. Taking into account Lemma 2.1(2), we obtain
$\{0\} \subsetneq W_0 \subsetneq Z_0$ and $\dim_F Z_0 \ge 2$.~$\square$

{\bf Completion of the proof of Theorem 1.1}

Suppose that there exists a non-commutative centrally essential $F$-algebra $R$ of dimension $\dim_F R \le 5$, and choose such an algebra of minimal dimension. By the centrality of all idempotents \cite[Lemma 2.3]{MT18} and the minimality of $\dim_F R$, the algebra $R$ is local.

Since $R$ is non-commutative, $\dim_F(R/Z) \ge 2$. Since $1 \in Z \setminus Z_0$, we have the direct inclusion $F \cdot 1 \oplus Z_0 \subseteq Z$, whence $\dim_F Z \ge \dim_F Z_0 + 1$. By Lemma 2.2 we have $\dim_F Z_0 \ge 2$, therefore
$$
\dim_F R = \dim_F(R/Z) + \dim_F Z \ge 2 + (\dim_F Z_0 + 1) \ge 5.
$$
Hence all inequalities become equalities: $\dim_F R = 5$, $\dim_F Z_0 = 2$, $\dim_F W_0 = 1$, $\dim_F Z = 3$, and $Z = F \cdot 1 \oplus Z_0$. Since $5$ is a prime number and $f = [R/J : F]$ divides $5$ with $J \neq 0$, we have $f = 1$, $R/J \cong F$, and $\dim_F J = 4$.

Choose a basis $\{x, w\}$ of the space $Z_0$, where $W_0 = Fw$ and $x \in Z_0 \setminus W_0$. We show that $rx \in Z_0$ for every $r \in J$. For $r \in Z_0$ we have $rx \in Z_0^2 \subseteq Z_0$. For
$r \in J \setminus Z_0$, as in the proof of Lemma 2.2, there exists $c \in Z_0 \setminus \{0\}$ with
$0 \neq rc \in Z_0$ (the element $c \in Z \setminus \{0\}$ with $0 \neq rc \in Z$ cannot lie in
$Z \setminus Z_0 \subseteq R^*$, otherwise $r = (rc)c^{-1} \in Z_0$). Decomposing $c = \lambda x + \mu w$ ($\lambda, \mu \in F$) and taking into account $rw = 0$, we obtain $0 \neq rc = \lambda (rx) \in Z_0$. Hence
$\lambda \neq 0$ and $rx = \lambda^{-1}(rc) \in Z_0 \setminus \{0\}$.

Thus the operator $L_x : J \to Z_0$, $L_x(r) = rx$, is an $F$-linear map with kernel $\ker L_x \subseteq Z_0$. Then
$$
2 = \dim_F Z_0 \ge \dim_F \operatorname{Im}(L_x) = \dim_F J - \dim_F \ker L_x \ge 4 - 2 = 2.
$$
Hence $\operatorname{Im}(L_x) = Z_0$, and there exists $u \in J$ such that $ux = x$, whence
$(1 - u)x = 0$. Since $1 - u \in R^*$, we obtain $x = 0$. Contradiction.

The existence of a $6$-dimensional non-commutative centrally essential algebra over an arbitrary field $F$ is given by the $6$-dimensional algebra with basis $\{1, a, b, c, s_1, s_2\}$ and multiplication table of the radical
$J = \langle a, b, c, s_1, s_2 \rangle_F$:
$$
ac = ca = s_1, \quad bc = cb = s_2, \quad ab = s_1,
$$
$$
ba = a^2 = b^2 = c^2 = 0, \quad J s_1 = J s_2 = s_1 J = s_2 J = 0.
$$
Here $J^2 = \langle s_1, s_2 \rangle_F \subseteq \operatorname{Ann}_R(J)$, so $J^3 = 0$ and the algebra $R$ is associative. Its center equals $Z(R) = \langle 1, c, s_1, s_2 \rangle_F$. Then for any non-central element
$r = k_0 \cdot 1 + k_a a + k_b b + z$, where $z \in Z_0$ and $(k_a, k_b) \neq (0, 0)$, we have
$0 \neq rc = k_0 c + k_a s_1 + k_b s_2 \in Z(R)$.~$\square$

\section{Proof of Theorem 1.2}

1. If $R \cong R_1 \times R_2$ decomposed into a nontrivial direct product, then at least one factor $R_i$ would be a non-commutative centrally essential $F$-algebra of dimension
$\le 5$, which is impossible by Theorem 1.1.

2. By Lemma 2.1 the quotient algebra $K = R/J$ is a field of degree $f = [K : F]$, and $f$ divides
$\dim_F W_0$. From $\dim_F(R/Z) \ge 2$ it follows that $\dim_F Z \le 4$, and from $1 \in Z \setminus Z_0$ and Lemma 2.2 we obtain the estimates $1 \le \dim_F W_0 < \dim_F Z_0 \le 3$. Hence
$\dim_F W_0 \in \{1, 2\}$ and $\dim_F Z_0 \in \{2, 3\}$. Since $f \mid \dim_F W_0$, we have
$f \in \{1, 2\}$.

Suppose that $f = 2$. From $2 \mid \dim_F W_0$ and $\dim_F W_0 < \dim_F Z_0 \le 3$ we obtain
$\dim_F W_0 = 2$, $\dim_F Z_0 = 3$, and $\dim_F J = 6 - 2 = 4$. Then $\dim_F(J/Z_0) = 1$, i.e.,
$J = Z_0 \oplus F j_0$ for some $j_0 \in J \setminus Z_0$. Consequently, the ideal $J$ is commutative. As in the proof of Lemma 2.2, by central essentiality for
$j_0 \in J \setminus Z_0$ there exists $c \in Z_0 \setminus W_0$ such that $0 \neq j_0 c \in Z_0$. Then $Z_0 = F c \oplus W_0$. Since $[K : F] = 2$, the field $K = F(\bar{a})$ is generated by one element $\bar{a} = a + J$, where $a \in R \setminus J$. Hence $R = F \cdot 1 \oplus F a \oplus J$.

We verify that $Z_0$ is a two-sided ideal in $R$. For any $z \in Z_0$ the element $az$ lies in $J$, so it commutes with $J$ (since $J$ is commutative) and commutes with $a$: $(az)a = a(za) = a(az)$, since $z \in Z$. Then $az \in Z \cap J = Z_0$. Further, since
$J = F j_0 \oplus F c \oplus W_0$, $Z_0 = F c \oplus W_0$, and $J W_0 = 0$, while the elements $j_0 c \in Z_0$ and $c^2 \in Z_0$ lie in $Z_0$, we obtain $J Z_0 \subseteq Z_0$.

We now show that $J Z_0 \subseteq W_0$. For any $x \in \{j_0, c\} \subseteq J$, write
$xc \in Z_0 = F c \oplus W_0$ in the form $xc = \lambda c + w$, where $\lambda \in F$, $w \in W_0$. If
$\lambda \neq 0$, then $(\lambda \cdot 1 - x)c = -w$. Since the element $\lambda \cdot 1 - x$ is invertible in $R$, and $W_0$ is a two-sided ideal in $R$ by Lemma 2.1, we have
$c = -(\lambda \cdot 1 - x)^{-1} w \in W_0$. This contradicts the choice of $c \notin W_0$. Hence $\lambda = 0$, $xc \in W_0$ for $x \in \{j_0, c\}$, and $J Z_0 \subseteq W_0$. But then the one-dimensional $F$-factor $Z_0 / W_0$ is an $R$-module annihilated by the radical $J$, i.e., a vector space over the field $K = R/J$ of degree $[K : F] = 2$. This is impossible since
$2 \nmid 1$. Consequently, $f = 1$, $R/J \cong F$, and $\dim_F J = 5$.

3. If under $f = 1$ we had $\dim_F Z_0 = 2$, then $\dim_F W_0 = 1$ and $Z_0 = Fx \oplus Fw$. Then, as in the proof of Theorem 1.1, the linear map $L_x : J \to Z_0$ would have kernel $\ker L_x \subseteq Z_0$. Hence
$5 = \dim_F J = \dim_F \ker L_x + \dim_F \operatorname{Im}(L_x) \le 2 + 2 = 4$. Contradiction. Therefore $\dim_F Z_0 = 3$, $\dim_F Z = 4$, and $\dim_F W_0 \in \{1, 2\}$.~$\square$

\section{Proof of Theorem 1.3}

1. We first show that $J Z_0 \subseteq Z_0$. Let $r \in J \setminus Z_0$ and $z \in Z_0$. If $rz \notin Z_0$, then the vectors $r + Z_0$ and $rz + Z_0$ are linearly independent in the two-dimensional space
$J/Z_0$. Indeed, from $rz \equiv \lambda r \pmod{Z_0}$ with $\lambda \in F^*$ it would follow that
$r(z - \lambda \cdot 1) \in Z_0$ and $r \in Z_0$, since $z - \lambda \cdot 1 \in Z$ is invertible, while for $\lambda = 0$ we would have $rz \in Z_0$. But then $\{r + Z_0, rz + Z_0\}$ is a basis of $J/Z_0$, and in view of $r(rz) = r^2 z = (rz)r$ the algebra $R = F \cdot 1 \oplus Fr \oplus F(rz) \oplus Z_0$ is commutative. Contradiction. Hence $J Z_0 \subseteq Z_0$, and $Z_0$ is a central ideal in $R$.

The quotient algebra $\bar{J} = J/Z_0$ is a two-dimensional nilpotent $F$-algebra. If
$\bar{J}^2 \neq 0$, then by nilpotency $\dim_F \bar{J}^2 = 1$ and $\bar{J}^3 = 0$. Then for any $\bar{a} \in \bar{J} \setminus \bar{J}^2$ we have $\bar{J} = F\bar{a} \oplus \bar{J}^2$. Hence $\bar{J}^2 = F\bar{a}^2$ and $\bar{J} = F\bar{a} \oplus F\bar{a}^2$. But then
$J = Fa \oplus Fa^2 \oplus Z_0$ is commutative. Contradiction. Hence $J^2 \subseteq Z_0$.

Choose $a, b \in J$ such that $J = Fa \oplus Fb \oplus Z_0$. Since
$J^2 \subseteq Z_0 \subseteq Z$ and $J Z_0 \subseteq Z_0 \subseteq Z$, for any $x, y \in J$ and $z \in Z_0$ the following equalities hold:
$$
(xy)z = x(yz) = (xz)y = y(xz) = (yx)z,
$$
$$
(xy)x = x(xy) = x^2 y = y x^2 = (yx)x,
$$
$$
(xy)y = x y^2 = y^2 x = y(yx) = (yx)y.
$$
Substituting $x = a, y = b$, we obtain $[a, b]z = [a, b]a = [a, b]b = 0$, i.e., $[a, b]J = 0$. Since $Z_0 \subseteq Z(R)$, we have $[J, J] = F[a, b]$. Then
$[J, J] \subseteq \operatorname{Ann}_R(J) \cap Z_0 = W_0$.

We prove that $J Z_0 \subseteq W_0$ and $Z_0^2 = 0$. Indeed, if $\dim_F W_0 = 2$, choose
$c \in Z_0 \setminus W_0$. The map $L_c : J \to Z_0$ ($r \mapsto rc$) has kernel
$\ker L_c = \operatorname{Ann}_J(Z_0) \subseteq Z_0$, which contains $W_0$. Hence
$\dim_F \ker L_c \in \{2, 3\}$. If $\dim_F \ker L_c = 2$, then
$\dim_F \operatorname{Im}(L_c) = 5 - 2 = 3 = \dim_F Z_0$. Then $uc = c$ for some $u \in J$, whence $(1 - u)c = 0$ and $c = 0$, which is impossible. Consequently, $\ker L_c = Z_0$, $Z_0^2 = 0$, and
$J(Jc) = J^2 c \subseteq Z_0 c = \{0\}$. Then $JZ_0 = Jc \subseteq W_0$. Moreover,
$\dim_F(Jc) = 2$, so $JZ_0 = W_0$.

If $\dim_F W_0 = 1$, $W_0 = Fw$, set $W_1 = \{z \in Z_0 \mid Jz \subseteq W_0\}$. Since $J$ acts nilpotently on the nonzero finite-dimensional space $Z_0 / W_0$, in
$Z_0 / W_0$ there exists a nonzero vector annihilated by $J$, i.e.,
$W_0 \subsetneq W_1 \subseteq Z_0$. If $\dim_F W_1 = 2$, then $\dim_F(Z_0 / W_1) = 1$. Then the nilpotent action of $J$ on the one-dimensional space $Z_0 / W_1$ must be zero, whence
$J Z_0 \subseteq W_1$. Choosing $c_1 \in W_1 \setminus W_0$ and $c_2 \in Z_0 \setminus W_1$, we see that $L_{c_1} : J \to W_0$ is surjective. Then $H = \ker L_{c_1}$ has dimension $5 - 1 = 4$ and annihilates $W_1 = F c_1 \oplus W_0$. For any $h \in H$ and $x \in J$ we have $x c_2 \in W_1$ and
$[x, h] \in W_0$, whence
$$
x(h c_2) = (xh)c_2 = (hx + [x, h])c_2 = h(x c_2) + [x, h]c_2 = 0,
$$
i.e., $L_{c_2}(H) \subseteq W_0$. Then $\ker(L_{c_2}|_H) = \operatorname{Ann}_J(Z_0) \subseteq Z_0$ has dimension $\ge 4 - 1 = 3 = \dim_F Z_0$, whence $\operatorname{Ann}_J(Z_0) = Z_0$ and $Z_0^2 = 0$. But then for all $x, y \in J$ we have $x(y c_2) = (xy)c_2 \in Z_0 c_2 = \{0\}$, i.e.,
$c_2 \in W_1$. Contradiction. Consequently, $W_1 = Z_0$ and $J Z_0 \subseteq W_0$. The kernel of the map
$\Phi : J \to \operatorname{Hom}_F(Z_0/W_0, W_0)$, $\Phi(r)(z + W_0) = rz$, satisfies
$\ker \Phi = \operatorname{Ann}_J(Z_0) \subseteq Z_0$ and $\dim_F \ker \Phi \ge 5 - 2 = 3 = \dim_F Z_0$. Hence $\ker \Phi = Z_0$ and $Z_0^2 = 0$. Further, from $J^2 \subseteq Z_0$ and $J Z_0 \subseteq W_0$ it immediately follows that $J^3 \subseteq W_0$ and $J^4 = 0$.

2. Necessity follows from Lemma 2.1 (item 1). We prove sufficiency. Let
$\operatorname{Ann}_J(Z_0) \subseteq Z_0$ and $r \in R \setminus \{0\}$. If $r \notin J$, then
$r = \lambda \cdot 1 + j$, where $\lambda \in F^*, j \in J$. Then for $0 \neq w \in W_0$ we have
$rw = \lambda w \in W_0 \setminus \{0\} \subseteq Z \setminus \{0\}$. If
$r \in Z_0 \setminus \{0\}$, then $r \cdot 1 = r \in Z \setminus \{0\}$. If
$r \in J \setminus Z_0$, then $r \notin \operatorname{Ann}_J(Z_0)$. Hence there exists
$z \in Z_0$ with $0 \neq rz \in J Z_0 \subseteq Z_0 \subseteq Z$.

3. For $\dim_F W_0 = 2$ ($W_0 = \langle s_1, s_2 \rangle_F$, $Z_0 = \langle c, s_1, s_2 \rangle_F$) choose $a, b \in J \setminus Z_0$ with $ac = s_1$ and $bc = s_2$. Writing
$xy \equiv \gamma(x, y)c \pmod{W_0}$, where $x, y \in \{a, b\}$, in view of $[a, b] \in W_0$ we have
$\gamma(a, b) = \gamma(b, a)$. From the associativity identities $(aa)b = a(ab)$ and $(ab)b = a(bb)$ we obtain the equalities $\gamma(a, a) s_2 = \gamma(a, b) s_1$ and $\gamma(a, b) s_2 = \gamma(b, b) s_1$. Then, by linear independence of $s_1, s_2$, we obtain
$\gamma(a, a) = \gamma(a, b) = \gamma(b, a) = \gamma(b, b) = 0$, i.e., $J^2 \subseteq W_0$ and
$J^3 = 0$.~$\square$

\section{Classification of Family 1 ($\dim_F W_0 = 2$) over an arbitrary field}

In this section we give a complete classification of the algebras of Family 1 over an arbitrary field $F$ up to isomorphism.

\textbf{5.1. Lemma.}
Every $6$-dimensional non-commutative centrally essential $F$-algebra $R$ with $\dim_F W_0 = 2$ has a basis $\{1, a, b, c, s_1, s_2\}$, where $J = \langle a, b, c, s_1, s_2 \rangle_F$,
$Z_0 = \langle c, s_1, s_2 \rangle_F$, $W_0 = \langle s_1, s_2 \rangle_F$, in which the multiplication table of the radical $J$ has the form:
\begin{equation}
\label{eq:fam1_F}
\begin{aligned}
ac &= ca = s_1, & bc &= cb = s_2, & ab &= s_1, & ba &= 0, \quad c^2 = 0, \\
a^2 &= \alpha_1 s_1 + \alpha_2 s_2, & b^2 &= \beta_1 s_1 + \beta_2 s_2, & J W_0 &= W_0 J = 0,
\end{aligned}
\end{equation}
where $(\alpha_1, \alpha_2, \beta_1, \beta_2) \in F^4$. Conversely, for any quadruple
$(\alpha_1, \alpha_2, \beta_1, \beta_2) \in F^4$ the table \eqref{eq:fam1_F} defines a $6$-dimensional non-commutative centrally essential $F$-algebra $R_1(\alpha_1, \alpha_2, \beta_1, \beta_2)$.

\textbf{Proof.}
Choose $c \in Z_0 \setminus W_0$. By Theorem 1.3, the map
$L_c : J \to W_0$ ($r \mapsto rc$) has kernel $Z_0$ and induces an isomorphism
$\bar{L}_c : J/Z_0 \xrightarrow{\sim} W_0$. Choose a nonzero element
$s_1 \in [J, J] \subseteq W_0$, extend it to a basis $\{s_1, s_2\}$ of the space $W_0$, and choose $a_0, b_0 \in J \setminus Z_0$ such that $a_0 c = s_1$ and $b_0 c = s_2$. Then
$J = Fa_0 \oplus Fb_0 \oplus Z_0$. Hence $[J, J] = F[a_0, b_0] = Fs_1$ and
$[a_0, b_0] = \lambda s_1$ for some $\lambda \in F^*$. Replacing $b_0$ by $\lambda^{-1}b_0$ and $s_2$ by $\lambda^{-1}s_2$, we preserve the equalities $a_0 c = s_1$, $b_0 c = s_2$ and achieve
$[a_0, b_0] = s_1$. Writing $b_0 a_0 = \delta_1 s_1 + \delta_2 s_2$ and setting
$a = a_0 - \delta_2 c$, $b = b_0 - \delta_1 c$, we preserve $ac = s_1$, $bc = s_2$, $[a, b] = s_1$ and obtain $ba = b_0 a_0 - \delta_1 s_1 - \delta_2 s_2 = 0$. Hence $ab = s_1$.

Conversely, for any quadruple $(\alpha_1, \alpha_2, \beta_1, \beta_2) \in F^4$ the table \eqref{eq:fam1_F} satisfies $J^2 \subseteq W_0$ and $J W_0 = W_0 J = 0$. Then $J^3 = 0$ and multiplication is associative. We have $Z_0 = \langle c, s_1, s_2 \rangle_F$,
$W_0 = \langle s_1, s_2 \rangle_F$, $[a, b] = s_1 \neq 0$. Moreover, for
$r = x_1 a + x_2 b + z \in J$, where $z \in Z_0$, the equality $rc = x_1 s_1 + x_2 s_2 = 0$ is equivalent to $x_1 = x_2 = 0$. Hence $\operatorname{Ann}_J(Z_0) = Z_0$. By Theorem 1.3(2) the algebra $R_1(\alpha_1, \alpha_2, \beta_1, \beta_2)$ is centrally essential.~$\square$

\textbf{5.2. Proposition.}
Two algebras $R_1(\alpha_1, \alpha_2, \beta_1, \beta_2)$ and $R_1(\alpha_1', \alpha_2', \beta_1', \beta_2')$ over a field $F$ are isomorphic if and only if there exist elements $u \in F^*$ and
$t \in F$ such that:
\begin{equation}
\label{eq:fam1_action}
\begin{aligned}
\alpha_2' &= u^2 \alpha_2, \\
\alpha_1' &= u(\alpha_1 - 3 t \alpha_2), \\
\beta_2' &= \beta_2 - 2 t \alpha_1 + 3 t^2 \alpha_2, \\
\beta_1' &= u^{-1} \bigl(\beta_1 + t(1 - \beta_2) + t^2 \alpha_1 - t^3 \alpha_2\bigr).
\end{aligned}
\end{equation}
Equivalently: associating to the quadruple $(\alpha_1, \alpha_2, \beta_1, \beta_2) \in F^4$ the polynomial of degree $\le 3$
$$
P(X) = -\alpha_2 X^3 + \alpha_1 X^2 + (1 - \beta_2)X + \beta_1 \in F[X]_{\le 3},
$$
we find that two algebras are isomorphic if and only if their polynomials $P(X)$ and $P'(X)$ lie in the same orbit of the action of the affine group $\operatorname{Aff}_1(F) = F^* \ltimes F$ on the space $F[X]_{\le 3}$:
$$
P'(X) = u^{-1}P(uX + t) \quad \big((u, t) \in \operatorname{Aff}_1(F)\big).
$$

\textbf{Proof.}
An isomorphism of algebras is equivalent to the existence in $R_1(\alpha_1, \alpha_2, \beta_1, \beta_2)$ of a new canonical basis $\{1, a', b', c', s_1', s_2'\}$ with structure constants
$(\alpha_1', \alpha_2', \beta_1', \beta_2')$. By invariance of $J, Z_0, W_0$ and
$[J, J] = F s_1$ we have $c' = \nu c + w_c$, where $\nu \in F^*, w_c \in W_0$. Writing
$a' \equiv \mu a + \rho b \pmod{Z_0}$ ($\mu, \rho \in F$), from the condition
$a' c' = s_1' \in [J, J] = F s_1$ and the equality $a' c' = \mu \nu s_1 + \rho \nu s_2$ we obtain
$\rho = 0$, $\mu \in F^*$, and $s_1' = \mu \nu s_1$. Writing
$b' \equiv \eta a + \theta b \pmod{Z_0}$, where $\eta \in F, \theta \in F^*$, from
$s_1' = [a', b'] = \mu \theta s_1$ we find $\theta = \nu$. Consequently,
$s_2' = b' c' = \eta \nu s_1 + \nu^2 s_2$.

Since shifts by $W_0$ do not affect multiplication in $J$, it suffices to set
$a' = \mu a + x c$ and $b' = \eta a + \nu b + y c$, where $x, y \in F$. The condition $b' a' = 0$:
$$
b' a' = \eta \mu (\alpha_1 s_1 + \alpha_2 s_2) + (\eta x + y \mu) s_1 + \nu x s_2 = 0
$$
uniquely determines $x = -\nu^{-1} \eta \mu \alpha_2$ and
$y = -\eta \alpha_1 + \nu^{-1} \eta^2 \alpha_2$. Then in the original basis $\{s_1, s_2\}$ we have:
\begin{align*}
(a')^2 &= \mu^2 a^2 + 2 \mu x s_1 = (\mu^2 \alpha_1 - 2 \mu^2 \nu^{-1} \eta \alpha_2) s_1 + \mu^2 \alpha_2 s_2, \\
(b')^2 &= \eta^2 a^2 + \nu^2 b^2 + \eta \nu s_1 + 2 \eta y s_1 + 2 \nu y s_2 \\
&= (\nu^2 \beta_1 + \eta \nu - \eta^2 \alpha_1 + 2 \nu^{-1} \eta^3 \alpha_2) s_1 + (\nu^2 \beta_2 - 2 \eta \nu \alpha_1 + 3 \eta^2 \alpha_2) s_2.
\end{align*}
Expressing the old basis in terms of the new one:
$$
s_1 = (\mu \nu)^{-1} s_1', \qquad s_2 = \nu^{-2} s_2' - \mu^{-1} \nu^{-2} \eta s_1',
$$
and setting $u = \mu \nu^{-1} \in F^*$ and $t = \eta \nu^{-1} \in F$, we obtain:
\begin{align*}
\alpha_2' &= \mu^2 \nu^{-2} \alpha_2 = u^2 \alpha_2, \\
\alpha_1' &= \mu \nu^{-1} \alpha_1 - 2\mu \nu^{-2} \eta \alpha_2 - \mu \nu^{-2} \eta \alpha_2 = u(\alpha_1 - 3 t \alpha_2), \\
\beta_2' &= \beta_2 - 2\eta \nu^{-1} \alpha_1 + 3 \eta^2 \nu^{-2} \alpha_2 = \beta_2 - 2 t \alpha_1 + 3 t^2 \alpha_2, \\
\beta_1' &= \mu^{-1}\nu \bigl(\beta_1 + t - t^2 \alpha_1 + 2 t^3 \alpha_2 - t(\beta_2 - 2 t \alpha_1 + 3 t^2 \alpha_2)\bigr) \\
&= u^{-1}\bigl(\beta_1 + t(1 - \beta_2) + t^2 \alpha_1 - t^3 \alpha_2\bigr).
\end{align*}
Conversely, suppose that the quadruple $(\alpha_1', \alpha_2', \beta_1', \beta_2')$ is related to $(\alpha_1, \alpha_2, \beta_1, \beta_2)$ by relations \eqref{eq:fam1_action} for some $u \in F^*$ and $t \in F$. Consider in the algebra $R_1(\alpha_1, \alpha_2, \beta_1, \beta_2)$ the elements (corresponding to the choice of parameters $\nu = 1$, $\mu = u$, $\eta = t$, $x = -tu\alpha_2$, and $y = -t\alpha_1 + t^2\alpha_2$):
$$
a' = ua - tu\alpha_2 c, \, b' = ta + b + (-t\alpha_1 + t^2\alpha_2)c, \, c' = c, \quad s_1' = us_1, \, s_2' = ts_1 + s_2.
$$
Since $u \neq 0$, the transition matrix from the basis $\{1, a, b, c, s_1, s_2\}$ to the system
$\{1, a', b', c', s_1', s_2'\}$ is triangular with diagonal entries $1, u, 1, 1, u, 1$ and hence is nonsingular. By the computations above, in the new basis the relations
$a'c' = s_1'$, $b'c' = s_2'$, $a'b' = s_1'$, $b'a' = (c')^2 = 0$ hold, and the expansions
$(a')^2 = \alpha_1' s_1' + \alpha_2' s_2'$ and $(b')^2 = \beta_1' s_1' + \beta_2' s_2'$ have coefficients \eqref{eq:fam1_action}. This defines an isomorphism
$R_1(\alpha_1, \alpha_2, \beta_1, \beta_2) \cong R_1(\alpha_1', \alpha_2', \beta_1', \beta_2')$.
Finally, direct expansion of $u^{-1} P(uX + t)$ shows that formulas \eqref{eq:fam1_action} are exactly equivalent to the equality $P'(X) = u^{-1}P(uX + t)$. Since affine changes of variable
$X \mapsto uX + t$ ($u \in F^*, t \in F$) form the group
$\operatorname{Aff}_1(F) = F^* \ltimes F$ under composition
$(u_1, t_1)(u_2, t_2) = (u_1 u_2, u_1 t_2 + t_1)$, the rule $(P \cdot (u, t))(X) = u^{-1}P(uX + t)$ defines an action of the group $\operatorname{Aff}_1(F)$ on the space of polynomials $F[X]_{\le 3}$, whose orbits correspond bijectively to isomorphism classes of the algebras of Family
$R_1(\alpha_1, \alpha_2, \beta_1, \beta_2)$. $\square$

\textbf{5.3. Proposition.}
Let $F$ be a field of characteristic $\operatorname{char}(F) \neq 2, 3$, and let $\mathcal{S}(F)$ be a fixed system of representatives of the classes of squares $F^* / (F^*)^2$. Then every algebra of Family 1 over $F$ is isomorphic to one of the following canonical algebras
$R_1(\alpha_1, \alpha_2, \beta_1, \beta_2)$:
\begin{enumerate}
    \item \textbf{Subfamily 1A ($\alpha_1 = \alpha_2 = 0$, i.e., $a^2 = 0$):}
    \begin{itemize}
        \item the one-parameter family $R_1(0, 0, 0, \beta_2)$, where $\beta_2 \in F$;
        \item the single isolated algebra $R_1(0, 0, 1, 1)$.
    \end{itemize}
    \item \textbf{Subfamily 1B ($\alpha_2 = 0, \, \alpha_1 \neq 0$, i.e.,
    $a^2 \in [J, J] \setminus \{0\}$):}
    \begin{itemize}
        \item the one-parameter family $R_1(1, 0, \beta_1, 0)$, where $\beta_1 \in F$.
    \end{itemize}
    \item \textbf{Subfamily 1C ($\alpha_2 \neq 0$, i.e., $a^2 \notin [J, J]$):}
    \begin{itemize}
        \item for each $\omega \in \mathcal{S}(F)$, the two-parameter family
        $R_1(0, \omega, \beta_1, \beta_2)$, where $(\beta_1, \beta_2) \in F^2$.
    \end{itemize}
\end{enumerate}
The indicated algebras are pairwise non-isomorphic except for the single identification in Subfamily 1C:
$$
R_1(0, \omega, \beta_1, \beta_2) \cong R_1(0, \omega, -\beta_1, \beta_2), \quad \mbox{where} \,\,\,\, \omega \in \mathcal{S}(F), \;\; \beta_1, \beta_2 \in F.
$$
In particular, over a finite field $F = \mathbb{F}_q$ with $\gcd(q, 6) = 1$, Family 1 contains exactly $(q + 1) + q + 2 \cdot q \cdot \frac{q + 1}{2} = q^2 + 3q + 1$ isomorphism classes.

\textbf{Proof.}
By Proposition 5.2, the conditions $\alpha_1 = \alpha_2 = 0$ ($\deg P \le 1$),
$\alpha_2 = 0, \alpha_1 \neq 0$ ($\deg P = 2$), and $\alpha_2 \neq 0$ ($\deg P = 3$) are invariant under the action of $\operatorname{Aff}_1(F)$, so the subfamilies 1A, 1B, and 1C are pairwise disjoint. We analyze the orbits of action \eqref{eq:fam1_action} in each of them.

1. \textit{Subfamily 1A ($\alpha_1 = \alpha_2 = 0$).} From formulas \eqref{eq:fam1_action} we have
$\alpha'_1 = \alpha'_2 = 0$, $\beta'_2 = \beta_2$, and
$\beta'_1 = u^{-1}\bigl(\beta_1 + t(1 - \beta_2)\bigr)$. Since the parameter $\beta_2$ is an invariant of the orbit, algebras with distinct $\beta_2 \in F$ are pairwise non-isomorphic. If
$\beta_2 \neq 1$, then setting $u = 1$ and $t = -\beta_1(1 - \beta_2)^{-1}$, we obtain $\beta'_1 = 0$, which reduces the algebra to the unique canonical representative $R_1(0, 0, 0, \beta_2)$. If
$\beta_2 = 1$, then $\beta'_1 = u^{-1}\beta_1$. For $\beta_1 = 0$ we obtain the algebra $R_1(0, 0, 0, 1)$ (which belongs to the family $R_1(0, 0, 0, \beta_2)$ at $\beta_2 = 1$), while for $\beta_1 \neq 0$ the choice
$u = \beta_1 \in F^*$ yields the isolated algebra $R_1(0, 0, 1, 1)$, which is not isomorphic to
$R_1(0, 0, 0, 1)$.

2. \textit{Subfamily 1B ($\alpha_2 = 0$, $\alpha_1 \neq 0$).} Here formulas \eqref{eq:fam1_action} take the form:
$$
\alpha'_2 = 0, \quad \alpha'_1 = u\alpha_1, \quad
\beta'_2 = \beta_2 - 2t\alpha_1, \quad
\beta'_1 = u^{-1}\bigl(\beta_1 + t(1 - \beta_2) + t^2\alpha_1\bigr).
$$
Since $\operatorname{char}(F) \neq 2$ and $\alpha_1 \neq 0$, the conditions $\alpha'_1 = 1$ and
$\beta'_2 = 0$ uniquely determine the transformation parameters:
$u = \alpha_1^{-1} \in F^*$ and $t = \beta_2(2\alpha_1)^{-1} \in F$. Consequently, every orbit in Subfamily 1B contains exactly one canonical representative of the form $R_1(1, 0, \beta'_1, 0)$, where
$\beta'_1 \in F$, and all such algebras are pairwise non-isomorphic.

3. \textit{Subfamily 1C ($\alpha_2 \neq 0$).} From $\alpha'_2 = u^2\alpha_2$ and
$\alpha'_1 = u(\alpha_1 - 3t\alpha_2)$, in view of $\operatorname{char}(F) \neq 3$, we see that the condition
$\alpha'_1 = 0$ uniquely fixes the shift $t = \alpha_1(3\alpha_2)^{-1} \in F$, while the choice of
$u \in F^*$ reduces the coefficient $\alpha'_2 = u^2\alpha_2$ to the unique
representative $\omega \in \mathcal{S}(F)$ of the coset $\alpha_2(F^*)^2 \in F^*/(F^*)^2$.
Thus every algebra in Subfamily 1C is isomorphic to an algebra of the form
$R_1(0, \omega, \beta_1, \beta_2)$, where $\omega \in \mathcal{S}(F)$ and $(\beta_1, \beta_2) \in F^2$.

We check when two canonical algebras $R_1(0, \omega, \beta_1, \beta_2)$ and
$R_1(0, \omega', \beta'_1, \beta'_2)$ from Subfamily 1C are isomorphic. From $\alpha_1 = \alpha'_1 = 0$ and
$\alpha'_1 = -3tu\omega = 0$ it follows that $t = 0$. Then the equality $\omega' = u^2\omega$, by uniqueness of the representative in $\mathcal{S}(F)$, implies $\omega' = \omega$ and $u^2 = 1$, i.e.,
$u = \pm 1$. With $t = 0$ and $u = \pm 1$, formulas \eqref{eq:fam1_action} give $\beta'_2 = \beta_2$ and $\beta'_1 = \pm\beta_1$. Hence the only nontrivial identification is
$R_1(0, \omega, \beta_1, \beta_2) \cong R_1(0, \omega, -\beta_1, \beta_2)$.

Finally, over a finite field $F = \mathbb{F}_q$ with $\gcd(q, 6) = 1$ we have
$|\mathcal{S}(\mathbb{F}_q)| = 2$. The number of isomorphism classes in subfamilies 1A and 1B is
$(q + 1)$ and $q$, respectively. In Subfamily 1C, for each of the $2$ values of $\omega$ and $q$ values of $\beta_2$, the parameter $\beta_1 \in \mathbb{F}_q$ up to sign takes
$1 + \frac{q - 1}{2} = \frac{q + 1}{2}$ values (one value $\beta_1 = 0$ and $\frac{q - 1}{2}$ pairs $\{\pm\beta_1\}$ for $\beta_1 \neq 0$), which gives
$2 \cdot q \cdot \frac{q + 1}{2} = q(q + 1)$ classes. Summing, we obtain
$(q + 1) + q + q(q + 1) = q^2 + 3q + 1$ isomorphism classes.~$\square$

\textbf{5.4. Proposition.}
Let $F$ be a field of characteristic $2$, let $\mathcal{S}(F)$ be a system of representatives of the classes $F^* / (F^*)^2$, and let $\wp(F) = \{\tau^2 + \tau \mid \tau \in F\}$ be the Artin--Schreier additive subgroup. Then every algebra of Family 1 over $F$ is isomorphic to one and only one of the following canonical algebras:
\begin{enumerate}
    \item \textbf{Subfamily 1A ($\alpha_1 = \alpha_2 = 0$):} $R_1(0, 0, 0, \beta_2)$ ($\beta_2 \in F$) and $R_1(0, 0, 1, 1)$.
    \item \textbf{Subfamily 1B ($\alpha_2 = 0, \, \alpha_1 \neq 0$):}
    \begin{itemize}
        \item $R_1(1, 0, \beta_1, 1)$, where $\beta_1$ ranges over a system of representatives of the additive factor $F / F^2$;
        \item $R_1(1, 0, (1 + \beta_2)^2 \delta, \beta_2)$ for each $\beta_2 \in F \setminus \{1\}$, where $\delta$ ranges over a system of representatives of the additive factor $F / \wp(F)$.
    \end{itemize}
    \item \textbf{Subfamily 1C ($\alpha_2 \neq 0$):} $R_1(0, \omega, \beta_1, \beta_2)$ for all $\omega \in \mathcal{S}(F)$ and all $(\beta_1, \beta_2) \in F^2$ (all these algebras are pairwise non-isomorphic).
\end{enumerate}
In particular, over a finite field $F = \mathbb{F}_{2^m}$ ($q = 2^m$), Family 1 contains exactly $(q + 1) + (1 + 2(q - 1)) + q^2 = q^2 + 3q$ isomorphism classes.

\textbf{Proof.}
For $\operatorname{char}(F) = 2$ formulas \eqref{eq:fam1_action} take the form:
$$
\alpha_2' = u^2 \alpha_2, \, \alpha_1' = u(\alpha_1 + t \alpha_2), \,
\beta_2' = \beta_2 + t^2 \alpha_2, \,
\beta_1' = u^{-1}\bigl(\beta_1 + t(1 + \beta_2) + t^2 \alpha_1 + t^3 \alpha_2\bigr).
$$
Case 1 ($\alpha_1 = \alpha_2 = 0$) is analyzed verbatim as in Proposition 5.3.

In Case 2 ($\alpha_2 = 0, \, \alpha_1 \neq 0$), the condition $\alpha_1' = 1$ uniquely fixes
$u = \alpha_1^{-1}$. After reduction to $\alpha_1 = 1$, the stabilizer of this condition has $u = 1$, so $\beta_2' = \beta_2$ is an invariant of the orbit, and $\beta_1'$ transforms by the rule
$\beta_1' = \beta_1 + t(1 + \beta_2) + t^2$, where $t \in F$. For $\beta_2 = 1$ we obtain
$\beta_1' = \beta_1 + t^2$, so the orbits correspond bijectively to the cosets of the additive factor group $F / F^2$. For $\beta_2 \neq 1$, the substitution $t = (1 + \beta_2)\tau$ ($\tau \in F$) gives $\beta_1' = \beta_1 + (1 + \beta_2)^2(\tau^2 + \tau)$, so the complete orbit invariant for a given $\beta_2$ is the coset $\beta_1 (1 + \beta_2)^{-2} + \wp(F) \in F / \wp(F)$.

In Case 3 ($\alpha_2 \neq 0$), first by choosing $u \in F^*$ with $t = 0$ we reduce the coefficient
$\alpha_2' = u^2\alpha_2$ to the unique representative $\omega \in \mathcal{S}(F)$, after which, for $\alpha_2 = \omega$ and $u = 1$, by the shift $t = \alpha_1 \omega^{-1}$ we achieve
$\alpha_1' = \alpha_1 + t\omega = 0$. If two canonical algebras
$R_1(0, \omega, \beta_1, \beta_2)$ and $R_1(0, \omega', \beta_1', \beta_2')$ are isomorphic, then from
$\omega' = u^2\omega$, by uniqueness of the representative in $\mathcal{S}(F)$, it follows that
$\omega' = \omega$ and $u^2 = 1$, whence $(u - 1)^2 = 0$ and $u = 1$. Then the condition
$\alpha_1' = t\omega = 0$ gives $t = 0$, so $\beta_1' = \beta_1$ and $\beta_2' = \beta_2$.

Finally, over a finite field $F = \mathbb{F}_{2^m}$ we have $F^2 = F$, $|\mathcal{S}(F)| = 1$, and
$[F : \wp(F)] = 2$, which gives $(q + 1) + (2q - 1) + q^2 = q^2 + 3q$ isomorphism classes.~$\square$

\textbf{5.5. Proposition.}
Let $F$ be a field of characteristic $3$, let $\mathcal{S}(F)$ be a system of representatives of the classes
$F^* / (F^*)^2$, and for each pair $(\omega, \beta_2) \in \mathcal{S}(F) \times F$ let an
$\mathbb{F}_3$-linear map be given:
$\varphi_{\omega, \beta_2} : F \to F$,
$\varphi_{\omega, \beta_2}(t) = \omega t^3 - (1 - \beta_2)t$. Then every algebra of Family 1 over $F$ is isomorphic to one of the following canonical algebras:
\begin{enumerate}
    \item \textbf{Subfamily 1A ($\alpha_1 = \alpha_2 = 0$):} $R_1(0, 0, 0, \beta_2)$ ($\beta_2 \in F$) and $R_1(0, 0, 1, 1)$.
    \item \textbf{Subfamily 1B ($\alpha_2 = 0, \, \alpha_1 \neq 0$):} $R_1(1, 0, \beta_1, 0)$ ($\beta_1 \in F$).
    \item \textbf{Subfamily 1C$_1$ ($\alpha_2 \neq 0, \, \alpha_1 \neq 0$):} $R_1(1, \alpha_2, \beta_1, 0)$ ($\alpha_2 \in F^*, \, \beta_1 \in F$).
    \item \textbf{Subfamily 1C$_2$ ($\alpha_2 \neq 0, \, \alpha_1 = 0$):} for each $\omega \in \mathcal{S}(F)$ and $\beta_2 \in F$, the algebras $R_1(0, \omega, \beta_1, \beta_2)$, where $\beta_1$ ranges over a set of representatives of the orbits of the group $\{\pm 1\}$ on the factor space $F / \operatorname{Im}(\varphi_{\omega, \beta_2})$.
\end{enumerate}
The indicated algebras are pairwise non-isomorphic. In particular:
\begin{itemize}
    \item over an algebraically closed field $F = \overline{F}$ of characteristic $3$, Subfamily 1C$_2$ reduces to a single one-parameter family
    $R_1(0, 1, 0, \beta_2)$ ($\beta_2 \in \overline{F}$);
    \item over a finite field $F = \mathbb{F}_q$ ($q = 3^m$) with a fixed nonsquare
    $\varepsilon \in \mathbb{F}_q^* \setminus (\mathbb{F}_q^*)^2$ and a fixed element
    $\delta_0 \in \mathbb{F}_q \setminus \wp_3(\mathbb{F}_q)$, where
    $\wp_3(\mathbb{F}_q) = \{\tau^3 - \tau \mid \tau \in \mathbb{F}_q\}$, Subfamily 1C$_2$ consists of $3q - 1$ isomorphism classes: two algebras $R_1(0, \omega, 0, 1)$
    ($\omega \in \{1, \varepsilon\}$), one algebra $R_1(0, \omega, 0, \beta_2)$ for each case with
    $(1 - \beta_2)\omega^{-1} \notin (\mathbb{F}_q^*)^2$, and two algebras
    $R_1(0, \omega, 0, \beta_2)$ and $R_1(0, \omega, \omega d^3 \delta_0, \beta_2)$ for each case with
    $(1 - \beta_2)\omega^{-1} = d^2 \in (\mathbb{F}_q^*)^2$. In total, over $\mathbb{F}_{3^m}$, Family 1 contains exactly $(q + 1) + q + (q^2 - q) + (3q - 1) = q^2 + 4q$ isomorphism classes.
\end{itemize}

\textbf{Proof.}
For $\operatorname{char}(F) = 3$ formulas~\eqref{eq:fam1_action} take the form:
\[
\alpha_2' = u^2 \alpha_2, \quad
\alpha_1' = u \alpha_1, \quad
\beta_2' = \beta_2 + t \alpha_1, \quad
\beta_1' = u^{-1}\bigl(\beta_1 + t(1 - \beta_2) + t^2 \alpha_1 - t^3 \alpha_2\bigr).
\]
From the first two equalities it is clear that the conditions $\alpha_1 = 0$ and $\alpha_2 = 0$ are invariant under the action of the group $\operatorname{Aff}_1(F)$, which splits Family 1 into four pairwise disjoint subfamilies 1A, 1B, 1C$_1$, and 1C$_2$.

1. \textit{Subfamily 1A ($\alpha_1 = \alpha_2 = 0$).} This case is analyzed verbatim as in Proposition 5.3 and yields the family $R_1(0, 0, 0, \beta_2)$, where $\beta_2 \in F$, and the isolated algebra $R_1(0, 0, 1, 1)$.

2--3. \textit{Subfamilies 1B and 1C$_1$ ($\alpha_1 \neq 0$).} For $\alpha_1 \neq 0$, the normalization conditions $\alpha_1' = u\alpha_1 = 1$ and $\beta_2' = \beta_2 + t\alpha_1 = 0$ uniquely determine the transformation parameters:
$$
u = \alpha_1^{-1} \in F^*, \qquad t = -\beta_2 \alpha_1^{-1} \in F.
$$
In particular, for an already reduced quadruple of the form $(1, \alpha_2, \beta_1, 0)$, the conditions $\alpha_1' = 1$ and $\beta_2' = 0$ give $u = 1$ and $t = 0$, whence $\alpha_2' = \alpha_2$ and $\beta_1' = \beta_1$. Consequently, every orbit with $\alpha_1 \neq 0$ contains exactly one representative of the form
$R_1(1, \alpha_2, \beta_1, 0)$, where $(\alpha_2, \beta_1) \in F^2$. Namely, for $\alpha_2 = 0$ we obtain Subfamily 1B, while for $\alpha_2 \in F^*$ we obtain Subfamily 1C$_1$.

4. \textit{Subfamily 1C$_2$ ($\alpha_2 \neq 0, \, \alpha_1 = 0$).} By choosing $u \in F^*$ with
$t = 0$, the coefficient $\alpha_2' = u^2\alpha_2$ is reduced to the unique representative
$\omega \in \mathcal{S}(F)$. For an algebra with $\alpha_1 = 0$ and $\alpha_2 = \omega$, preservation of the equality $\alpha_2' = u^2\omega \in \mathcal{S}(F)$ is equivalent to $\alpha_2' = \omega$ and
$u \in \{1, -1\}$. In this case $\beta_2' = \beta_2$ is an invariant, and $\beta_1$ transforms by the formula
$$
\beta_1' = u^{-1}\bigl(\beta_1 - \varphi_{\omega, \beta_2}(t)\bigr), \quad
\varphi_{\omega, \beta_2}(t) = \omega t^3 - (1 - \beta_2)t, \quad \mbox{where } \, u \in \{\pm 1\},\; t \in F.
$$
Since $\operatorname{char}(F) = 3$, the map $\varphi_{\omega, \beta_2}$ is $\mathbb{F}_3$-linear, its image $\operatorname{Im}(\varphi_{\omega, \beta_2})$ is an $\mathbb{F}_3$-subspace of $F$, and the element $u = -1$ acts on $F / \operatorname{Im}(\varphi_{\omega, \beta_2})$ by multiplication by $-1$. This gives the required description of the isomorphism classes.

If $F = \overline{F}$ is algebraically closed, then $\mathcal{S}(\overline{F}) = \{1\}$, and the equation $t^3 - (1 - \beta_2)t = y$ is solvable in $\overline{F}$ for every $y \in \overline{F}$, so
$\operatorname{Im}(\varphi_{1, \beta_2}) = \overline{F}$ and $\beta_1$ can always be annihilated.

Now let $F = \mathbb{F}_q$ ($q = 3^m$) and $\mathcal{S}(\mathbb{F}_q) = \{1, \varepsilon\}$. For $\beta_2 = 1$ we have $\varphi_{\omega, 1}(t) = \omega t^3$; since $t \mapsto t^3$ is a Frobenius automorphism of the field $\mathbb{F}_q$, the map $\varphi_{\omega, 1}$ is bijective, whence $\beta_1$ is annihilated and there arise $2$ classes $R_1(0, \omega, 0, 1)$, where $\omega \in \{1, \varepsilon\}$.

For $\beta_2 \in \mathbb{F}_q \setminus \{1\}$ we have
$\ker \varphi_{\omega, \beta_2} = \{t \in \mathbb{F}_q \mid t = 0 \text{ or } t^2 = (1 - \beta_2)\omega^{-1}\}$. If $(1 - \beta_2)\omega^{-1} \notin (\mathbb{F}_q^*)^2$, then
$\ker \varphi_{\omega, \beta_2} = \{0\}$. Then, by finiteness of $\mathbb{F}_q$, the map
$\varphi_{\omega, \beta_2}$ is surjective, and there arises exactly $1$ class $R_1(0, \omega, 0, \beta_2)$. If, however, $(1 - \beta_2)\omega^{-1} = d^2$, where $d \in \mathbb{F}_q^*$, then the substitution $t = d\tau$ gives
$\varphi_{\omega, \beta_2}(d\tau) = \omega d^3(\tau^3 - \tau)$. Then
$\operatorname{Im}(\varphi_{\omega, \beta_2}) = \omega d^3 \wp_3(\mathbb{F}_q)$ has index $3$ in
$\mathbb{F}_q$. The three cosets in $\mathbb{F}_q / \omega d^3 \wp_3(\mathbb{F}_q)$ are represented by $0$ and $\pm \omega d^3 \delta_0$, with the nonzero classes identified by the action
$u = -1$. This gives exactly $2$ isomorphism classes independent of the choice of sign of $d$.

For each $\beta_2 \in \mathbb{F}_q \setminus \{1\}$, exactly one of the values
$\omega \in \{1, \varepsilon\}$ makes $(1 - \beta_2)\omega^{-1}$ a square, while the other makes it a nonsquare. This gives $2 + 1 = 3$ classes for each $\beta_2 \neq 1$. In total, in Subfamily 1C$_2$ we obtain $2 + 3(q - 1) = 3q - 1$ classes, and in all of Family 1 --
$(q + 1) + q + (q^2 - q) + (3q - 1) = q^2 + 4q$ classes.~$\square$

\section{Classification of Families 2 and 3 ($\dim_F W_0 = 1$) over an arbitrary field}

We first establish the canonical form of the multiplication table for algebras of Families 2 and 3 over an arbitrary field $F$.

\textbf{6.1. Lemma.}
Let $F$ be an arbitrary field. Every $6$-dimensional non-commutative centrally essential $F$-algebra $R$ with $\dim_F W_0 = 1$ has a basis $\{1, a, b, c_1, c_2, w\}$ ($W_0 = Fw$,
$Z_0 = \langle c_1, c_2, w \rangle_F$) in which the following relations hold:
\begin{equation}
\label{eq:fam23_dual_F}
\begin{aligned}
ac_1 = c_1a = w, \quad ac_2 = c_2a = 0, \quad bc_1 = c_1b = 0, \\
bc_2 = c_2b = w, \quad Z_0^2 = 0, \quad J W_0 = W_0 J = 0,
\end{aligned}
\end{equation}
and the products of the elements $a$ and $b$ have the form:
\begin{equation}
\label{eq:fam23_mult_F}
\begin{aligned}
a^2 &= \lambda_1 c_1 + \lambda_2 c_2 + \alpha w, & ab &= \lambda_2 c_1 + \lambda_3 c_2 + (\gamma + 1)w, \\
ba &= \lambda_2 c_1 + \lambda_3 c_2 + \gamma w, & b^2 &= \lambda_3 c_1 + \lambda_4 c_2 + \beta w,
\end{aligned}
\end{equation}
where $\lambda_1, \lambda_2, \lambda_3, \lambda_4, \alpha, \beta, \gamma \in F$. Conversely, for any tuple $(\lambda_1, \lambda_2, \lambda_3, \lambda_4, \alpha, \beta, \gamma) \in F^7$ the relations \eqref{eq:fam23_dual_F}--\eqref{eq:fam23_mult_F} define a $6$-dimensional non-commutative centrally essential $F$-algebra (of Family 2 if $\lambda_1 = \lambda_2 = \lambda_3 = \lambda_4 = 0$, and of Family 3 otherwise).

\textbf{Proof.} By Theorem 1.3 we have $\operatorname{Ann}_J(Z_0) = Z_0$ and $Z_0^2 = 0$, so the bilinear pairing $J/Z_0 \times Z_0/W_0 \to W_0$ given by
$(r + Z_0, z + W_0) \mapsto rz$ is well defined and nondegenerate. Choose an element
$w \in W_0 \setminus \{0\}$, an arbitrary basis $\{c_{1,0} + W_0, c_{2,0} + W_0\}$ in $Z_0/W_0$, and the dual basis $\{a_0 + Z_0, b_0 + Z_0\}$ in $J/Z_0$, for which
$$
a_0 c_{1,0} = w, \quad a_0 c_{2,0} = 0, \quad b_0 c_{1,0} = 0, \quad b_0 c_{2,0} = w.
$$
Since $[a_0, b_0] \in [J, J] \setminus \{0\} = F^* w$, there exists a scalar $\kappa \in F^*$ such that $[a_0, b_0] = \kappa w$. Set
$$
a = a_0, \quad b = \kappa^{-1} b_0, \quad c_1 = c_{1,0}, \quad c_2 = \kappa c_{2,0}.
$$
Then $[a, b] = \kappa^{-1}[a_0, b_0] = w$,
$bc_2 = (\kappa^{-1}b_0)(\kappa c_{2,0}) = b_0 c_{2,0} = w$, and the equalities $ac_1 = w$ and
$ac_2 = bc_1 = 0$ are preserved, which gives relations \eqref{eq:fam23_dual_F}.

Write $a^2 = \lambda_1 c_1 + \lambda_2 c_2 + \alpha w$, $ba = \mu_1 c_1 + \mu_2 c_2 + \gamma w$, $ab = ba + w = \mu_1 c_1 + \mu_2 c_2 + (\gamma + 1)w$, and $b^2 = \nu_1 c_1 + \nu_2 c_2 + \beta w$. From the associativity identities $(a^2)b = a(ab)$ and $(ab)b = a(b^2)$, by virtue of \eqref{eq:fam23_dual_F}, we obtain
$\lambda_2 w = \mu_1 w$ and $\mu_2 w = \nu_1 w$, whence $\mu_1 = \lambda_2$ and $\nu_1 = \mu_2$. Setting $\lambda_3 = \mu_2 = \nu_1$ and $\lambda_4 = \nu_2$, we arrive at \eqref{eq:fam23_mult_F}.

Conversely, for any tuple $(\lambda_1, \dots, \lambda_4, \alpha, \beta, \gamma) \in F^7$ all eight triples $(xy)z$ and $x(yz)$ ($x, y, z \in \{a, b\}$) coincide (giving $\lambda_1 w$ for three $a$'s, $\lambda_2 w$ for two $a$'s and one $b$, $\lambda_3 w$ for one $a$ and two
$b$'s, and $\lambda_4 w$ for three $b$'s), while any triple of elements from
$J = \langle a, b, c_1, c_2, w \rangle_F$ containing an element from $U = \langle c_1, c_2, w \rangle_F$ is zero. Thus multiplication is associative, and the algebra $R$ is local with radical $J(R) = J$ and $R/J \cong F$.

For any element $r = x_1 a + x_2 b + u \in J$ ($x_1, x_2 \in F$, $u \in U$) from \eqref{eq:fam23_dual_F} we have
$[r, a] = -x_2 w$, $[r, b] = x_1 w$, and also $rc_1 = x_1 w$ and $rc_2 = x_2 w$. Hence it follows that $Z_0 = Z(R) \cap J = U$, $W_0 = \operatorname{Ann}_R(J) \cap Z_0 = Fw \ne \{0\}$, and the condition
$rZ_0 = 0$ is equivalent to $x_1 = x_2 = 0$, i.e., $\operatorname{Ann}_J(Z_0) = Z_0$. Since
$[a, b] = w \ne 0$ and $JZ_0 = Fw \subseteq Z_0$, by Theorem 1.3(2) the algebra $R$ is a non-commutative centrally essential $F$-algebra.~$\square$

\textbf{6.2. Lemma.}
Let $\operatorname{char}(F) \neq 2$. Then in any algebra with multiplication table \eqref{eq:fam23_dual_F}--\eqref{eq:fam23_mult_F}, by shifting the representatives $a, b$ by elements of $Z_0$, one can make the parameters $\alpha, \beta, \gamma$ vanish ($\alpha = \beta = \gamma = 0$) without changing the elements $c_1, c_2, w$ and the coefficients
$(\lambda_1, \lambda_2, \lambda_3, \lambda_4)$.

\textbf{Proof.}
Set $a' = a + z_1 c_1 + z_2 c_2$ and $b' = b + u_1 c_1 + u_2 c_2$ ($z_i, u_i \in F$). In view of $Z_0^2 = 0$ and $Z_0 \subseteq Z(R)$, relations \eqref{eq:fam23_dual_F} and $[a', b'] = w$ are preserved, and
\begin{align*}
(a')^2 &= \lambda_1 c_1 + \lambda_2 c_2 + (\alpha + 2 z_1)w, \\
(b')^2 &= \lambda_3 c_1 + \lambda_4 c_2 + (\beta + 2 u_2)w, \\
b' a' &= \lambda_2 c_1 + \lambda_3 c_2 + (\gamma + u_1 + z_2)w.
\end{align*}
Since $2 \in F^*$, the choice $z_1 = -\alpha / 2$, $u_2 = -\beta / 2$, $u_1 = 0$, and $z_2 = -\gamma$ makes the new parameters $\alpha' = \alpha + 2z_1$, $\beta' = \beta + 2u_2$, and
$\gamma' = \gamma + u_1 + z_2$ vanish.~$\square$

\textbf{6.3. Proposition.}
Let $F$ be an arbitrary field.

1. If $\operatorname{char}(F) \neq 2$, then in Family 2 ($\dim_F W_0 = 1$, $J^3 = 0$) there exists a unique, up to isomorphism, algebra defined by relations \eqref{eq:fam23_dual_F} and
$$
a^2 = 0, \qquad b^2 = 0, \qquad ab = w, \qquad ba = 0.
$$
2. If $\operatorname{char}(F) = 2$, then by the shift $a \mapsto a + \gamma c_2$ the parameter $\gamma$ is made to vanish ($ba = 0$, $ab = w$), and the isomorphism classes of algebras of Family 2 are in bijection with the elements of the additive factor group $F / \wp(F)$ by the Artin--Schreier subgroup $\wp(F) = \{\tau^2 + \tau \mid \tau \in F\}$ via the invariant
$\alpha \beta + \wp(F) \in F / \wp(F)$. In particular:
\begin{itemize}
    \item over any field $F$ of characteristic $2$ with $\wp(F) = F$ (for example, over an algebraically or separably closed field of characteristic $2$), Family 2 has exactly $1$ isomorphism class ($\alpha = \beta = 0$);
    \item over any finite field $F = \mathbb{F}_{2^m}$, Family 2 has exactly $2$ isomorphism classes with representatives $(\alpha, \beta) = (0, 0)$ and $(\alpha, \beta) = (1, \beta_0)$, where
    $\beta_0 \in \mathbb{F}_{2^m} \setminus \wp(\mathbb{F}_{2^m})$.
\end{itemize}

\textbf{Proof.}
1. The assertion follows directly from Lemma 6.2 for
$\lambda_1 = \lambda_2 = \lambda_3 = \lambda_4 = 0$.

2. Let $\operatorname{char}(F) = 2$. In view of $Z_0 \subseteq Z(R)$ and $Z_0^2 = 0$, for any
$x \in J$ and $z \in Z_0$ we have $(x + z)^2 = x^2 + 2xz + z^2 = x^2$. Hence the shift
$a \mapsto a + \gamma c_2$ makes $\gamma$ vanish ($ba = 0$, $ab = w$) without changing $\alpha$ and
$\beta$.

Any passage to a new canonical basis with $\gamma' = 0$ is given by a nonsingular substitution
$a' = pa + qb + z$, $b' = ra + sb$ with matrix
$M = \begin{pmatrix} p & r \\ q & s \end{pmatrix} \in \operatorname{GL}_2(F)$
($d = ps + qr = \det M \neq 0$) and a uniquely chosen shift $z \in F c_2'$ ensuring
$b'a' = 0$. Then $w' = [a', b'] = d w$, $c_1' = sc_1 + rc_2$, $c_2' = qc_1 + pc_2$. Since
$(a')^2 = (pa + qb)^2$, the coefficients $(\alpha, \beta)$ transform by the rule:
$$
\alpha' = d^{-1}(\alpha p^2 + pq + \beta q^2), \qquad \beta' = d^{-1}(\alpha r^2 + rs + \beta s^2).
$$
Multiplying the expressions for $d\alpha'$ and $d\beta'$, taking into account $\operatorname{char}(F) = 2$ and the equalities $p^2 s^2 + q^2 r^2 = (ps + qr)^2 = d^2$, $pqrs = qr(d + qr) = (qr)^2 + (qr)d$, we obtain:
\begin{align*}
d^2 \alpha' \beta' &= \alpha^2 p^2 r^2 + \beta^2 q^2 s^2 + \alpha\beta(p^2 s^2 + q^2 r^2) + (\alpha pr + \beta qs)(ps + qr) + pqrs \\
&= d^2 \alpha\beta + (\alpha pr + \beta qs + qr)^2 + (\alpha pr + \beta qs + qr)d.
\end{align*}
Then $\alpha' \beta' + \alpha \beta = \tau^2 + \tau \in \wp(F)$, where
$\tau = d^{-1}(\alpha pr + \beta qs + qr)$. Hence the coset
$\alpha\beta + \wp(F) \in F / \wp(F)$ is an isomorphism invariant.

Conversely, we show that every pair $(\alpha, \beta)$ can be reduced to a canonical pair determined only by its class $\delta = \alpha\beta + \wp(F)$:
\begin{itemize}
    \item for $\alpha = 0$, the substitution $a' = a$, $b' = \beta a + b$ ($\det M = 1$) gives $(a')^2 = 0$,
    $(b')^2 = (\beta + \beta)w = 0$, i.e., the pair $(0, 0)$ (and $(0, 0)$ is equivalent to $(1, 0)$ via the substitution $a' = a + b$, $b' = b$);
    \item for $\alpha \neq 0$, the substitution $a' = \alpha^{-1} a$, $b' = b$ ($d = \alpha^{-1}$,
    $w' = \alpha^{-1} w$) gives $(a')^2 = \alpha^{-1} w = w'$ and
    $(b')^2 = \beta w = (\alpha\beta) w'$, i.e., the pair $(1, \alpha\beta)$;
    \item if $\delta_2 = \delta_1 + \tau^2 + \tau$ ($\tau \in F$), then the substitution $a' = a$,
    $b' = \tau a + b$ ($d = 1$) takes $(1, \delta_1)$ to $(1, \delta_2)$.
\end{itemize}
Consequently, the map $(\alpha, \beta) \mapsto \alpha\beta + \wp(F)$ establishes a bijection between the set of isomorphism classes of Family 2 and the group $F / \wp(F)$. Over $F = \mathbb{F}_{2^m}$ we have $|F / \wp(F)| = 2$. $\square$

\textbf{6.4. Proposition.}
Let $F$ be a field of characteristic $\operatorname{char}(F) \neq 2$. Then every algebra of Family 3 reduces to the canonical form \eqref{eq:fam23_dual_F}--\eqref{eq:fam23_mult_F} with $\alpha = \beta = \gamma = 0$ and
$\lambda = (\lambda_1, \lambda_2, \lambda_3, \lambda_4) \neq (0, 0, 0, 0)$. Two such algebras with quadruples $(\lambda_1, \lambda_2, \lambda_3, \lambda_4)$ and
$(\lambda_1', \lambda_2', \lambda_3', \lambda_4')$ are isomorphic if and only if the corresponding nonzero symmetric trilinear forms $T$ and $T'$ on $F^2$ are projectively equivalent under the action of the group $\operatorname{GL}_2(F)$, i.e., $T'(u, v, t) = \kappa T(Mu, Mv, Mt)$ for some $M \in \operatorname{GL}_2(F)$ and
$\kappa \in F^*$.

In particular, if $\operatorname{char}(F) \neq 2, 3$, then the isomorphism classes of algebras of Family 3 are in bijection with the projective equivalence classes of nonzero binary cubic forms
$$
P(X, Y) = \lambda_1 X^3 + 3 \lambda_2 X^2 Y + 3 \lambda_3 X Y^2 + \lambda_4 Y^3
$$
over the field $F$.

\textbf{Proof.}
By Lemma 6.2, for any basis $\{\bar{a}, \bar{b}\}$ of the factor space $V = J/Z_0$, by shifting the representatives $a, b \in J$ by elements of $Z_0$, one can make the parameters $\alpha, \beta, \gamma$ vanish ($\alpha = \beta = \gamma = 0$). Since $J Z_0 \subseteq W_0$ and $J W_0 = W_0 J = 0$, for any $x, y, z \in J$ the product $(xy)z$ does not change when $x, y, z$ are replaced by other representatives of the same cosets modulo $Z_0$. Moreover, this product does not depend on the order of the factors, since $[J, J] \subseteq W_0$ and
$$
(xy)z - (yx)z = [x, y]z = 0, \qquad (xy)z - (xz)y = x[y, z] = 0.
$$
By virtue of the relations
$$
a^3 = \lambda_1 w, \quad a^2 b = aba = ba^2 = \lambda_2 w, \quad ab^2 = bab = b^2 a = \lambda_3 w, \quad b^3 = \lambda_4 w
$$
the equality $(xy)z = T(u, v, t)w$ in coordinates $u = (u_1, u_2)$, $v = (v_1, v_2)$,
$t = (t_1, t_2) \in F^2$ of the classes $\bar{x}, \bar{y}, \bar{z}$ with respect to the basis
$\{\bar{a}, \bar{b}\}$ defines a nonzero symmetric trilinear form
$T : F^2 \times F^2 \times F^2 \to F$:
\begin{align*}
T(u, v, t) = \lambda_1 u_1 v_1 t_1 + \lambda_2 (u_1 v_1 t_2 + u_1 v_2 t_1 + u_2 v_1 t_1) +\\ \lambda_3 (u_1 v_2 t_2 + u_2 v_1 t_2 + u_2 v_2 t_1) + \lambda_4 u_2 v_2 t_2.
\end{align*}
When the basis is changed by $(\bar{a}', \bar{b}') = (\bar{a}, \bar{b}) M$ with matrix
$M = \begin{pmatrix} p & r \\ q & s \end{pmatrix} \in \operatorname{GL}_2(F)$, where
$\bar{a}' = p\bar{a} + q\bar{b}$, $\bar{b}' = r\bar{a} + s\bar{b}$, the vector with coordinates
$u = (u_1, u_2)$ in the new basis $\{\bar{a}', \bar{b}'\}$ has coordinates
$Mu = (p u_1 + r u_2, \, q u_1 + s u_2)$ in the old basis $\{\bar{a}, \bar{b}\}$, and the element $w$ is replaced by $w' = [a', b'] = (\det M)w$. Then the trilinear form $T'$ relative to the new basis and element $w'$ has the form
$$
T'(u, v, t) = (\det M)^{-1} T(Mu, Mv, Mt).
$$
If $T$ and $T'$ are related by the equality $T'(u, v, t) = \kappa T(M_0 u, M_0 v, M_0 t)$, where
$M_0 \in \operatorname{GL}_2(F)$, $\kappa \in F^*$, then set $\mu = \kappa \det M_0 \in F^*$ and
$M = \mu M_0$. In view of $\det M = \mu^2 \det M_0$ and the trilinearity of $T$, we obtain
\begin{align*}
(\det M)^{-1} T(Mu, Mv, Mt) &= \mu^{-2}(\det M_0)^{-1} \mu^3 T(M_0 u, M_0 v, M_0 t) \\
&= \kappa T(M_0 u, M_0 v, M_0 t) = T'(u, v, t).
\end{align*}
Performing the basis change in $J/Z_0$ with matrix $M$ and passing to the dual basis in $Z_0/W_0$ with
$w' = (\det M)w$, we obtain an algebra with trilinear form $T'$ and some coefficients
$\alpha', \beta', \gamma'$, which are again made to vanish by Lemma 6.2 without changing $T'$. Consequently, the algebras are isomorphic if and only if $T$ and $T'$ are projectively equivalent.

Finally, for $\operatorname{char}(F) \neq 2, 3$, every symmetric trilinear form $T$ is uniquely recovered from the binary cubic form
$$
P(u) = P(X, Y) = T(u, u, u) = \lambda_1 X^3 + 3\lambda_2 X^2 Y + 3\lambda_3 X Y^2 + \lambda_4 Y^3,
$$
where $u = (X, Y) \in F^2$, by the polarization formula:
$$
T(u, v, t) = \frac{1}{6}\Bigl(P(u + v + t) - P(u + v) - P(u + t) - P(v + t) + P(u) + P(v) + P(t)\Bigr),
$$
and $P$ transforms by the law $P'(X, Y) = (\det M)^{-1} P(pX + rY, \, qX + sY)$. $\square$

We now give a complete classification of Family 3 over perfect fields of characteristic $2$, including all finite fields $\mathbb{F}_{2^m}$ and algebraically closed fields of characteristic $2$.

\textbf{6.5. Proposition.}
Let $F$ be a field of characteristic $2$. Every algebra of Family 3 reduces to the canonical form \eqref{eq:fam23_dual_F}--\eqref{eq:fam23_mult_F} with $\gamma = 0$, specified by the tuple of parameters
$(\lambda_1, \lambda_2, \lambda_3, \lambda_4; \alpha, \beta)$ and the nonzero binary cubic form
$$
P(X, Y) = \lambda_1 X^3 + \lambda_2 X^2 Y + \lambda_3 X Y^2 + \lambda_4 Y^3 \in F[X, Y],
$$
whose discriminant is $\operatorname{disc}(P) = D(\lambda)^2$, where $D(\lambda) = \lambda_1 \lambda_4 + \lambda_2 \lambda_3$. Moreover:

1. If the form $P(X, Y)$ is separable ($D(\lambda) \neq 0$), then by shifting $c_1, c_2$ by elements of
$W_0$ the parameters $\alpha$, $\beta$ are made to vanish, and the isomorphism classes of such algebras are in bijection with the projective equivalence classes of separable binary cubic forms $P(X, Y)$ over the field $F$.

2. If the field $F$ is perfect (in particular, $F = \mathbb{F}_{2^m}$ or $F = \overline{F}$), then the inseparable forms with $D(\lambda) = 0$ split into two projective equivalence orbits:
$P = Y^3$ ($\lambda = (0, 0, 0, 1)$) and $P = X Y^2$ ($\lambda = (0, 0, 1, 0)$), each of which corresponds to exactly two isomorphism classes of algebras: $(\alpha, \beta) = (0, 0)$ and
$(\alpha, \beta) = (1, 0)$.

In particular:

a) over any algebraically closed field $F = \overline{F}$ of characteristic $2$, Family 3 has exactly $5$ isomorphism classes: $(0,0,0,1; 0,0)$, $(0,0,0,1; 1,0)$, $(0,0,1,0; 0,0)$,
$(0,0,1,0; 1,0)$, and $(0,1,1,0; 0,0)$;

b) over any finite field $F = \mathbb{F}_{2^m}$ ($m \ge 1$), Family 3 has exactly $7$ isomorphism classes: the indicated $5$ classes, the class $(0, 1, 1, \beta_0; 0, 0)$, where
$\beta_0 \in \mathbb{F}_{2^m} \setminus \wp(\mathbb{F}_{2^m})$, and the unique class with
$\alpha = \beta = 0$ corresponding to an irreducible cubic form over $\mathbb{F}_{2^m}$.

\textbf{Proof.}
Since $\operatorname{char}(F) = 2$, $Z_0 \subseteq Z(R)$, and $Z_0^2 = 0$, for any $x \in J$ and
$z \in Z_0$ we have $(x + z)^2 = x^2$. Therefore shifts of $a, b$ by elements of $Z_0$ do not change the squares $a^2, b^2$, and the shift $a \mapsto a + \gamma c_2$ makes $\gamma$ vanish without changing
$\alpha, \beta$, and $\lambda_i$. Extending the symmetric trilinear form $T$, defined by the equality
$(xy)z = T(\bar{x}, \bar{y}, \bar{z})w$ on $V = J/Z_0$, to the free $F[X, Y]$-module
$V \otimes_F F[X, Y]$, we obtain a formal homogeneous cubic polynomial
\begin{align*}
P(X, Y) &= T_{F[X,Y]}(X\bar{a} + Y\bar{b}, \, X\bar{a} + Y\bar{b}, \, X\bar{a} + Y\bar{b}) \\
&= \lambda_1 X^3 + 3\lambda_2 X^2 Y + 3\lambda_3 X Y^2 + \lambda_4 Y^3 \\
&= \lambda_1 X^3 + \lambda_2 X^2 Y + \lambda_3 X Y^2 + \lambda_4 Y^3 \in F[X, Y].
\end{align*}
The coefficients of the formal polynomial $P(X, Y)$ uniquely determine the quadruple $(\lambda_1, \lambda_2, \lambda_3, \lambda_4)$ over any field of characteristic $2$ (including over
$\mathbb{F}_2$). As in the proof of Proposition 6.4, when the basis is changed by
$(\bar{a}', \bar{b}') = (\bar{a}, \bar{b})M$ with matrix
$M = \begin{pmatrix} p & r \\ q & s \end{pmatrix} \in \operatorname{GL}_2(F)$, we have
$P'(X, Y) = (\det M)^{-1} P(pX + rY, \, qX + sY)$, and every projective equivalence of forms $P$ and $P'$ is realized by a suitable basis change in $J/Z_0$.

Consider an admissible change of representatives of the basis of $Z_0/W_0$ modulo $W_0$:
$c_1 = c_1' + \xi_1 w$, $c_2 = c_2' + \xi_2 w$, where $\xi_1, \xi_2 \in F$. Since $J W_0 = 0$, relations \eqref{eq:fam23_dual_F} are preserved, and after restoring $\gamma' = 0$ by shifting $a$, the coefficients $\alpha, \beta$ transform by the rule
$$
(\alpha', \beta') = (\alpha, \beta) + (\xi_1, \xi_2) \begin{pmatrix} \lambda_1 & \lambda_3 \\ \lambda_2 & \lambda_4 \end{pmatrix}.
$$

1. The determinant of the matrix $\begin{pmatrix} \lambda_1 & \lambda_3 \\ \lambda_2 & \lambda_4 \end{pmatrix}$ in characteristic $2$ equals $D(\lambda) = \lambda_1 \lambda_4 + \lambda_2 \lambda_3$, and its square coincides with the discriminant $\operatorname{disc}(P) = D(\lambda)^2$ of the form $P(X, Y)$. If $D(\lambda) \neq 0$, this matrix is invertible over $F$, so for any
$(\alpha, \beta) \in F^2$ there exist unique $\xi_1, \xi_2 \in F$ making $\alpha'$ and
$\beta'$ vanish. Thus the isomorphism classes of algebras with $D(\lambda) \neq 0$ correspond bijectively to the projective equivalence classes of separable binary cubic forms.

2. Let the field $F$ be perfect and $D(\lambda) = \lambda_1\lambda_4 + \lambda_2\lambda_3 = 0$. If
$\lambda_1 = \lambda_2 = 0$, then $P = Y^2(\lambda_3 X + \lambda_4 Y)$. If
$(\lambda_1, \lambda_2) \neq (0, 0)$, then $(\lambda_3, \lambda_4) = k(\lambda_1, \lambda_2)$ for some $k \in F$, whence, since $F^2 = F$, we have
$$
P(X, Y) = (X^2 + k Y^2)(\lambda_1 X + \lambda_2 Y) = (X + \sqrt{k}\, Y)^2 (\lambda_1 X + \lambda_2 Y).
$$
Thus every inseparable form decomposes as $L_1^2 L_2$ for some nonzero linear forms $L_1$, $L_2$, and is therefore projectively equivalent either to $Y^3$ (when $L_1, L_2$ are proportional) or to $XY^2$ (when $L_1, L_2$ are linearly independent).

a) \textit{The case $\lambda = (0, 0, 0, 1)$ ($P = Y^3$).} The shift $(\xi_1, \xi_2)$ changes
$(\alpha, \beta)$ to $(\alpha, \beta + \xi_2)$, allowing $\beta$ to be annihilated ($\beta = 0$). The stabilizer of the form $Y^3$ in $\operatorname{GL}_2(F)$ under the action
$M \mapsto (\det M)^{-1} P(pX + rY, \, qX + sY)$ consists of the upper triangular matrices $M = \begin{pmatrix} s^2 & r \\ 0 & s \end{pmatrix}$, where $s \in F^*$, $r \in F$, and $\det M = s^3$. Under this change $a' = s^2 a$ and $w' = s^3 w$, whence $(a')^2 = s^4 \alpha w = (s\alpha) w'$, i.e.,
$\alpha' = s\alpha$ (while $\beta'$ is again annihilated by shifting $c_2'$ without changing $\alpha'$). Since $s \in F^*$ is arbitrary, exactly two classes arise: $\alpha = 0$ and $\alpha = 1$. They are non-isomorphic because for any $x = \mu a + z \in \operatorname{Ann}_J(J^2) = \langle a, Z_0 \rangle_F$, where
$\mu \in F$, $z \in Z_0$, in characteristic $2$ we have $x^2 = \mu^2 a^2 = \mu^2 \alpha w$. For
$\alpha = 0$, the square of every element of the ideal $\operatorname{Ann}_J(J^2)$ is zero, whereas for $\alpha = 1$ we have $a^2 = w \neq 0$.

b) \textit{The case $\lambda = (0, 0, 1, 0)$ ($P = X Y^2$).} The shift $(\xi_1, \xi_2)$ changes
$(\alpha, \beta)$ to $(\alpha, \beta + \xi_1)$, allowing $\beta$ to be made $0$. Since
$(qX + sY)^2 = q^2 X^2 + s^2 Y^2$, the stabilizer of the form $X Y^2$ in $\operatorname{GL}_2(F)$ consists of the diagonal matrices $M = \begin{pmatrix} p & 0 \\ 0 & 1 \end{pmatrix}$ ($p \in F^*$, $\det M = p$). Under this change $a' = pa$, $b' = b$, $w' = pw$, $c_1' = c_1$, $c_2' = p c_2$, whence
$(a')^2 = p^2 \alpha w = (p\alpha) w'$ and $(b')^2 = c_1'$, i.e., $\alpha' = p\alpha$ and
$\beta' = 0$. We obtain exactly two classes: $\alpha = 0$ and $\alpha = 1$, which are non-isomorphic (the map $x + Z_0 \mapsto x^2$ is well defined on $J/Z_0$, so the line
$\langle \bar{a} \rangle \subset J/Z_0$ is invariantly distinguished by the condition $x^2 \in W_0$, with
$a^2 = 0$ for $\alpha = 0$ and $a^2 = w \neq 0$ for $\alpha = 1$).

Over an algebraically closed field $F = \overline{F}$, the only separable orbit is $X^2 Y + X Y^2$, which gives $2 + 2 + 1 = 5$ classes. Over a finite field $F = \mathbb{F}_q$
($q = 2^m$, $m \ge 1$), the separable binary cubics form exactly $3$ orbits under the action of
$\operatorname{PGL}_2(\mathbb{F}_q)$:
\begin{itemize}
\item[(i)] forms with three distinct roots in $\mathbb{P}^1(\mathbb{F}_q)$: the orbit with representative $X^2 Y + X Y^2$ (by $3$-transitivity of the action of $\operatorname{PGL}_2(\mathbb{F}_q)$ on
$\mathbb{P}^1(\mathbb{F}_q)$);
\item[(ii)] forms with one root in $\mathbb{P}^1(\mathbb{F}_q)$ and a pair of conjugate roots in
$\mathbb{P}^1(\mathbb{F}_{q^2}) \setminus \mathbb{P}^1(\mathbb{F}_q)$: they reduce to the form
$Y(X^2 + XY + \beta Y^2)$, where $\beta \notin \wp(\mathbb{F}_q)$, on which the shifts
$X \mapsto X + \tau Y$ act as $\beta \mapsto \beta + \tau^2 + \tau$. Since
$[\mathbb{F}_q : \wp(\mathbb{F}_q)] = 2$, we obtain a unique orbit with representative
$Y(X^2 + XY + \beta_0 Y^2)$;
\item[(iii)] irreducible cubic forms over $\mathbb{F}_q$: each such form has stabilizer of order $3$ in
$\operatorname{PGL}_2(\mathbb{F}_q)$, so the size of its orbit equals
$|\operatorname{PGL}_2(\mathbb{F}_q)|/3 = (q^3 - q)/3$, which coincides with the total number of projective irreducible cubics over $\mathbb{F}_q$.
\end{itemize}
In total, Family 3 over $\mathbb{F}_{2^m}$ has exactly $2 + 2 + 3 = 7$ isomorphism classes.~$\square$

\textbf{6.6. Proposition.} 
Let $F$ be a perfect field of characteristic~$3$ and let $\mathcal{S}(F)$ be a system of representatives of the classes of $F^* / (F^*)^2$. Then every algebra of family~3 over $F$ (in the canonical form \eqref{eq:fam23_dual_F}--\eqref{eq:fam23_mult_F} with $\alpha = \beta = \gamma = 0$) is isomorphic to one and only one of the following $3 + |\mathcal{S}(F)|$ canonical algebras defined by the quadruple 
$(\lambda_1, \lambda_2, \lambda_3, \lambda_4)$:
$$
(0, 0, 1, 0), \qquad (0, 0, 0, 1), \qquad (0, 0, 1, 1), \qquad (0, \omega, 0, 1) \quad (\omega \in \mathcal{S}(F)).
$$
In particular, in family 3 over an algebraically closed field of characteristic~$3$ there are exactly $4$ isomorphism classes, and over any finite field $\mathbb{F}_q$ ($q = 3^m$) there are exactly $5$ isomorphism classes: $(0,0,1,0)$, $(0,0,0,1)$, $(0,0,1,1)$, $(0,1,0,1)$, and $(0,\varepsilon,0,1)$, where 
$\varepsilon \in \mathbb{F}_q^* \setminus (\mathbb{F}_q^*)^2$.

\textbf{Proof.}
By Proposition 6.4 and since the scalar matrices $c I_2 \in \operatorname{GL}_2(F)$ act on the forms $T$ by multiplication by $c^{-2} c^3 = c \in F^*$, the isomorphism classes of family~3 are in bijective correspondence with the orbits of the group $\operatorname{GL}_2(F)$ on the space of nonzero symmetric trilinear forms on $V = F^2$ under the action 
$T'(x, y, z) = (\det M)^{-1} T(Mx, My, Mz)$, or equivalently, with the $\operatorname{PGL}_2(F)$-orbits on the projectivization $\mathbb{P}((\operatorname{Sym}^3(F^2))^*)$. Note that under 
$\operatorname{char}(F) = 3$ the modules $(\operatorname{Sym}^3(F^2))^*$ and $\operatorname{Sym}^3(F^2)$ are not isomorphic over $\operatorname{GL}_2(F)$. Under the basis change 
$(\bar{a}', \bar{b}') = (\bar{a}, \bar{b})M$ with matrix 
$M = \begin{pmatrix} p & r \\ u & s \end{pmatrix} \in \operatorname{GL}_2(F)$ and determinant 
$d = \det M = ps - ur$, a direct expansion of $T'(x, y, z) = d^{-1} T(Mx, My, Mz)$ taking into account $\operatorname{char}(F) = 3$ gives the transformation formulas:
\begin{align*}
\lambda_1' &= d^{-1}(p^3 \lambda_1 + u^3 \lambda_4),\\ 
\lambda_2' &= d^{-1}\bigl(p^2 r \lambda_1 + (p^2 s - pur)\lambda_2 + (u^2 r - pus)\lambda_3 + u^2 s \lambda_4\bigr), \\
\lambda_3' &= d^{-1}\bigl(p r^2 \lambda_1 + (u r^2 - prs)\lambda_2 + (p s^2 - urs)\lambda_3 + u s^2 \lambda_4\bigr),\\
\lambda_4' &= d^{-1}(r^3 \lambda_1 + s^3 \lambda_4).
\end{align*}
This shows that the subspace 
$K_0 = \{T \mid T(v, v, v) = 0 \text{ for all } v \in V\} = \{(0, \lambda_2, \lambda_3, 0)\}$ is $\operatorname{GL}_2(F)$-invariant. Consider two cases:

1. \textit{Case $T \in K_0 \setminus \{0\}$ ($\lambda_1 = \lambda_4 = 0$).} In this case the factor $d = ps - ur$ in the expressions for $\lambda_2'$ and $\lambda_3'$ cancels:
$$
\begin{pmatrix} \lambda_2' \\ \lambda_3' \end{pmatrix} = \begin{pmatrix} p & -u \\ -r & s \end{pmatrix} \begin{pmatrix} \lambda_2 \\ \lambda_3 \end{pmatrix}.
$$
Since matrices of the form $\begin{pmatrix} p & -u \\ -r & s \end{pmatrix}$ range over the entire group 
$\operatorname{GL}_2(F)$, the action is transitive on $K_0 \setminus \{0\}$, which gives exactly one orbit with representative $(0, 0, 1, 0)$.

2. \textit{Case $T \notin K_0$ ($(\lambda_1, \lambda_4) \neq (0, 0)$).} Since the field $F$ is perfect, there exist unique $\mu_1, \mu_4 \in F$ (not both zero) such that 
$\lambda_1 = \mu_1^3$ and $\lambda_4 = \mu_4^3$, whence 
$p^3 \lambda_1 + u^3 \lambda_4 = (p\mu_1 + u\mu_4)^3$. Choosing $(p, u) = (-\mu_4, \mu_1)$ and extending the vector $(p, u)$ to a matrix $M \in \operatorname{GL}_2(F)$, we obtain $\lambda_1' = 0$ and 
$\lambda_4' \neq 0$. An additional diagonal change 
$M_1 = \begin{pmatrix} \lambda_4' & 0 \\ 0 & 1 \end{pmatrix}$ sends $(0, \lambda_4')$ to 
$(0, 1)$ without changing the condition $\lambda_1 = 0$.

Let us find the stabilizer of the condition $(\lambda_1, \lambda_4) = (0, 1)$ in $\operatorname{GL}_2(F)$. From 
$\lambda_1' = d^{-1} u^3 = 0$ it follows that $u = 0$, and then $d = ps$ and 
$\lambda_4' = (ps)^{-1} s^3 = p^{-1} s^2 = 1$, i.e., $p = s^2$, where $s \in F^*$, while the parameter 
$r \in F$ remains arbitrary. Substituting 
$p = s^2, u = 0, d = s^3, \lambda_1 = 0, \lambda_4 = 1$ into the general transformation formulas, we obtain the action of the stabilizer on $(\lambda_2, \lambda_3)$:
$$\lambda_2' = s^2 \lambda_2, \qquad \lambda_3' = s \lambda_3 - r \lambda_2.$$
This immediately yields pairwise disjoint orbits:
\begin{itemize}
\item[(i)] for $\lambda_2 = \lambda_3 = 0$: the orbit with representative $(0, 0, 0, 1)$;
\item[(ii)] for $\lambda_2 = 0, \, \lambda_3 \neq 0$: the choice $s = \lambda_3^{-1}$ gives a single orbit with representative $(0, 0, 1, 1)$;
\item[(iii)] for $\lambda_2 \neq 0$: the choice $r = s \lambda_3 \lambda_2^{-1}$ makes $\lambda_3'$ vanish, and the condition $\lambda_2' = s^2 \lambda_2$ preserves the class $\lambda_2 \in F^*/(F^*)^2$, since 
$s^2 \in (F^*)^2$, giving exactly one orbit with representative $(0, \omega, 0, 1)$ for each element $\omega \in \mathcal{S}(F)$.
\end{itemize}
In particular, for $F = \overline{F}$ we have $|\mathcal{S}(F)| = 1$ ($4$ classes), and for 
$F = \mathbb{F}_q$, $q = 3^m$, we have $|\mathcal{S}(\mathbb{F}_q)| = 2$ ($5$ classes). In the field 
$\mathbb{F}_q$ the map $x \mapsto x^3$ is an automorphism, therefore the matrices
$$
\begin{pmatrix}
p^3 & u^3\\
r^3 & s^3
\end{pmatrix},
\qquad
M = \begin{pmatrix}
p & r\\
u & s
\end{pmatrix} \in \operatorname{GL}_2(\mathbb{F}_q),
$$
range over the entire group $\operatorname{GL}_2(\mathbb{F}_q)$. Consequently, 
$\operatorname{PGL}_2(\mathbb{F}_q)$ acts transitively on $\mathbb{P}^1(\mathbb{F}_q)$, i.e., transitively permutes the $q + 1$ fibers of the projection 
$\mathbb{P}^3(\mathbb{F}_q) \setminus \mathbb{P}(K_0) \to \mathbb{P}^1(\mathbb{F}_q)$,
$$
[\lambda_1 : \lambda_2 : \lambda_3 : \lambda_4] \longmapsto [\lambda_1 : \lambda_4].
$$
Therefore the size of a full orbit in case 2 is $q + 1$ times the size of its intersection with the slice 
$(\lambda_1, \lambda_4) = (0, 1)$. In this slice the stabilizer orbits from (i), (ii), (iii) contain respectively $1$, $q - 1$, and twice $q(q - 1)/2$ points. Then the sizes of all five orbits in 
$\mathbb{P}^3(\mathbb{F}_q)$ are $q + 1$, $q + 1$, $q^2 - 1$, and twice $q(q^2 - 1)/2$, which sums to $q^3 + q^2 + q + 1 = |\mathbb{P}^3(\mathbb{F}_q)|$.~$\square$

\section{Analysis of the most important classes of fields and a summary classification}

Let us apply Propositions 5.3, 5.4, 5.5, 6.3, 6.4, 6.5, and 6.6 to the main classes of fields $F$.

\subsection{Algebraically closed field $F = \overline{F}$}

\begin{itemize}
    \item \textbf{Case $\mathrm{char}(F) \neq 2, 3$} (e.g., $F = \mathbb{C}$): $\mathcal{S}(F) = \{1\}$.
    \begin{itemize}
        \item \textit{Family 1:} one two-parameter family $R_1(0, 1, \beta_1, \beta_2)$ ($(\beta_1, \beta_2) \in F^2$ with the identification $(\beta_1, \beta_2) \sim (-\beta_1, \beta_2)$), two one-parameter families $R_1(0, 0, 0, \beta_2)$ ($\beta_2 \in F$) and $R_1(1, 0, \beta_1, 0)$ ($\beta_1 \in F$), and one isolated algebra $R_1(0, 0, 1, 1)$.
        \item \textit{Family 2:} $1$ isomorphism class ($a^2 = b^2 = ba = 0, \, ab = w$).
        \item \textit{Family 3:} $3$ classes of projective equivalence of binary cubic forms: a triple root $(1, 0, 0, 0)$ ($P = X^3$), a double and a simple root $(0, 1, 0, 0)$ ($P = 3X^2Y$), and three distinct roots $(0, 1, 1, 0)$ ($P = 3X^2Y + 3XY^2$).
    \end{itemize}
    \item \textbf{Case $\mathrm{char}(F) = 2$:} $\mathcal{S}(F) = \{1\}$, $F^2 = F$, and $\wp(F) = F$.
    \begin{itemize}
        \item \textit{Family 1} (Proposition 5.4): one two-parameter family $R_1(0, 1, \beta_1, \beta_2)$ ($(\beta_1, \beta_2) \in F^2$, pairwise non-isomorphic), two one-parameter families $R_1(0, 0, 0, \beta_2)$ and $R_1(1, 0, 0, \beta_2)$ ($\beta_2 \in F$), and one isolated algebra $R_1(0, 0, 1, 1)$.
        \item \textit{Family 2} (Proposition 6.3): $1$ isomorphism class ($\alpha = \beta = 0$).
        \item \textit{Family 3} (Proposition 6.5): $5$ isomorphism classes -- $(0,0,0,1; 0,0)$, $(0,0,0,1; 1,0)$, $(0,0,1,0; 0,0)$, $(0,0,1,0; 1,0)$, and $(0,1,1,0; 0,0)$.
    \end{itemize}
    \item \textbf{Case $\mathrm{char}(F) = 3$:} $\mathcal{S}(F) = \{1\}$.
    \begin{itemize}
        \item \textit{Family 1} (Proposition 5.5): one two-parameter family $R_1(1, \alpha_2, \beta_1, 0)$ ($\alpha_2 \in F^*, \, \beta_1 \in F$), three one-parameter families $R_1(0, 0, 0, \beta_2)$, $R_1(1, 0, \beta_1, 0)$, and $R_1(0, 1, 0, \beta_2)$, and one isolated algebra $R_1(0, 0, 1, 1)$.
        \item \textit{Family 2} (Proposition 6.3): $1$ isomorphism class.
        \item \textit{Family 3} (Proposition 6.6): $4$ isomorphism classes -- $(0,0,1,0)$, $(0,0,0,1)$, $(0,0,1,1)$, and $(0,1,0,1)$.
    \end{itemize}
\end{itemize}

\subsection{Field of real numbers $F = \mathbb{R}$}

Over $F = \mathbb{R}$ we have $\mathcal{S}(\mathbb{R}) = \{1, -1\}$.
\begin{itemize}
    \item \textbf{Family 1:} two two-parameter families $R_1(0, \pm 1, \beta_1, \beta_2)$ ($\beta_1 \ge 0$, $\beta_2 \in \mathbb{R}$), two one-parameter families $R_1(0, 0, 0, \beta_2)$ ($\beta_2 \in \mathbb{R}$) and $R_1(1, 0, \beta_1, 0)$ ($\beta_1 \in \mathbb{R}$), and one isolated algebra $R_1(0, 0, 1, 1)$.
    \item \textbf{Family 2:} $1$ isomorphism class.
    \item \textbf{Family 3:} $4$ classes of projective equivalence of real binary cubic forms:
    \begin{enumerate}
        \item a triple real root: $P = X^3$, $(\lambda_1, \lambda_2, \lambda_3, \lambda_4) = (1, 0, 0, 0)$;
        \item a double and a simple real root: $P = 3 X^2 Y$, $(\lambda_1, \lambda_2, \lambda_3, \lambda_4) = (0, 1, 0, 0)$;
        \item three distinct real roots ($\mathrm{disc}(P) > 0$): $P = 3 X^2 Y + 3 X Y^2$, $(\lambda_1, \lambda_2, \lambda_3, \lambda_4) = (0, 1, 1, 0)$;
        \item one real and two complex conjugate roots ($\mathrm{disc}(P) < 0$): $P = 3 X^2 Y + Y^3$, $(\lambda_1, \lambda_2, \lambda_3, \lambda_4) = (0, 1, 0, 1)$.
    \end{enumerate}
\end{itemize}

\subsection{Finite fields $F = \mathbb{F}_q$}

\begin{itemize}
    \item \textbf{Case $\gcd(q, 6) = 1$} (let $\varepsilon \in \mathbb{F}_q^* \setminus (\mathbb{F}_q^*)^2$ be a fixed non-square):
    in family 1 there are $q^2 + 3q + 1$ classes (Proposition 5.3), in family 2 there is $1$ class (Proposition 6.3), and in family 3 there are $5$ classes of projective equivalence of binary cubic forms:
    \begin{enumerate}
        \item a triple root in $\mathbb{P}^1(\mathbb{F}_q)$: $P = X^3$, $(\lambda_1, \lambda_2, \lambda_3, \lambda_4) = (1, 0, 0, 0)$;
        \item a double and a simple root in $\mathbb{P}^1(\mathbb{F}_q)$: $P = 3 X^2 Y$, $(\lambda_1, \lambda_2, \lambda_3, \lambda_4) = (0, 1, 0, 0)$;
        \item three distinct roots in $\mathbb{P}^1(\mathbb{F}_q)$: $P = 3 X^2 Y + 3 X Y^2$, $(\lambda_1, \lambda_2, \lambda_3, \lambda_4) = (0, 1, 1, 0)$;
        \item one root in $\mathbb{P}^1(\mathbb{F}_q)$ and a pair of conjugate roots in $\mathbb{P}^1(\mathbb{F}_{q^2}) \setminus \mathbb{P}^1(\mathbb{F}_q)$: $P(X, Y) = 3 Y(X^2 - \varepsilon Y^2) = 3 X^2 Y - 3\varepsilon Y^3$, $(\lambda_1, \lambda_2, \lambda_3, \lambda_4) = (0, 1, 0, -3\varepsilon)$;
        \item an irreducible cubic form over $\mathbb{F}_q$ (all such forms constitute one $\mathrm{PGL}_2(\mathbb{F}_q)$-orbit, since the stabilizer of each of them is $C_3$, and the orbit size $(q^3 - q)/3$ equals the number of projective irreducible cubics over $\mathbb{F}_q$).
    \end{enumerate}
Moreover, in the projectivization $\mathbb{P}^3(\mathbb{F}_q)$ the sizes of these five $\mathrm{PGL}_2(\mathbb{F}_q)$-orbits are respectively $q+1$, $q(q+1)$, 
$(q^3-q)/6$, $(q^3-q)/2$, and $(q^3-q)/3$, which sums to 
$q^3+q^2+q+1 = |\mathbb{P}^3(\mathbb{F}_q)|$. In total, over $\mathbb{F}_q$ ($\gcd(q, 6) = 1$) there are exactly $(q^2 + 3q + 1) + 1 + 5 = q^2 + 3q + 7$ isomorphism classes.
    \item \textbf{Case $q = 3^m$ ($m \ge 1$):} by Proposition 5.5, Proposition 6.3, and Proposition 6.6 we obtain $(q^2 + 4q) + 1 + 5 = q^2 + 4q + 6$ isomorphism classes.
    \item \textbf{Case $q = 2^m$ ($m \ge 1$):} by Proposition 5.4, Proposition 6.3, and Proposition 6.5 we obtain $(q^2 + 3q) + 2 + 7 = q^2 + 3q + 9$ isomorphism classes (for $q = 2$ this is $10 + 2 + 7 = 19$ algebras, in agreement with \cite{ALT26}).
\end{itemize}

\begin{table}[htbp]
\centering
\caption{Summary table of the classification of $6$-dimensional non-commutative centrally essential $F$-algebras}
\label{tab:summary_fields}
\vspace{2mm}
\scriptsize 
\setlength{\tabcolsep}{3pt} 

\begin{tabular}{@{} p{2.7cm} p{2.8cm} c c p{2.8cm} @{}}
\toprule
\textbf{Base field $F$} & \textbf{Family 1} \newline ($\dim W_0 = 2$) & \textbf{Fam. 2} \newline ($\dim W_0 = 1$, \newline $J^3 = 0$) & \textbf{Fam. 3} \newline ($\dim W_0 = 1$, \newline $J^3 \neq 0$) & \textbf{Total classes} \newline in dimension $6$ \\
\midrule
$F = \mathbb{F}_2$ & $10$ & $2$ & $7$ & $19$ \\
\addlinespace[2pt]
$F = \mathbb{F}_q$ ($q = 2^m$) & $q^2 + 3q$ & $2$ & $7$ & $q^2 + 3q + 9$ \\
\addlinespace[2pt]
$F = \mathbb{F}_q$ ($q = 3^m$) & $q^2 + 4q$ & $1$ & $5$ & $q^2 + 4q + 6$ \\
\addlinespace[2pt]
$F = \mathbb{F}_q$ ($\gcd(q, 6) = 1$) & $q^2 + 3q + 1$ & $1$ & $5$ & $q^2 + 3q + 7$ \\
\addlinespace[2pt]
$F = \overline{F}$ ($\mathrm{char} \neq 2, 3$) & $1$ two-par. + $2$ one-par. + $1$ & $1$ & $3$ & $1$ two-par. + $2$ one-par. + $5$ \\
\addlinespace[2pt]
$F = \overline{F}$ ($\mathrm{char} = 2$) & $1$ two-par. + $2$ one-par. + $1$ & $1$ & $5$ & $1$ two-par. + $2$ one-par. + $7$ \\
\addlinespace[2pt]
$F = \overline{F}$ ($\mathrm{char} = 3$) & $1$ two-par. + $3$ one-par. + $1$ & $1$ & $4$ & $1$ two-par. + $3$ one-par. + $6$ \\
\addlinespace[2pt]
$F = \mathbb{R}$ & $2$ two-par. + $2$ one-par. + $1$ & $1$ & $4$ & $2$ two-par. + $2$ one-par. + $6$ \\
\bottomrule
\end{tabular}
\vspace{4pt}
\parbox{0.95\textwidth}{\footnotesize \textit{Note:} ``two-par.'' and ``one-par.'' denote the number of two-parameter and one-parameter families, and the free term is the number of isolated isomorphism classes.}
\end{table}

\end{document}